\UseRawInputEncoding
\documentclass[12pt, twoside]{article}
\usepackage{amsmath,amsthm,amssymb}
\usepackage{times}
\usepackage{enumerate}
\usepackage{extarrows}
\usepackage{color}
\usepackage{tabularx}
\usepackage{multirow}

\usepackage {graphics}
\usepackage{graphicx}
\usepackage{url}
\usepackage{tikz-cd}
\def\titlerunning#1{\gdef\titrun{#1}}
\makeatletter
\def\author#1{\gdef\autrun{\def\and{\unskip, }#1}\gdef\@author{#1}}
\def\address#1{{\def\and{\\\hspace*{18pt}}\renewcommand{\thefootnote}{}%
		\footnote {#1}}%
	\markboth{\autrun}{\titrun}}
\makeatother
\def\email#1{e-mail: #1}
\def\subjclass#1{{\renewcommand{\thefootnote}{}%
		\footnote{\emph{Mathematics Subject Classification (2010):} #1}}}
\def\keywords#1{\par\medskip
	\noindent\textbf{Keywords.} #1}

\newtheorem{Result}{\textbf{Main Result}}
\newtheorem{theorem}{Theorem}[section]
\newtheorem{lemma}{Lemma}[section]
\newtheorem{definition}{Definition}[section]
\newtheorem{proposition}{Proposition}[section]
\newtheorem{remark}{Remark}[section]
\newtheorem{corollary}{Corollary}[section]

\newcommand{\R}{\mathbf{R}}
\newcommand{\T}{\mathbf{T}}

\numberwithin{equation}{section}

\newcommand{\PreserveBackslash}[1]{\let\temp=\\#1\let\\=\temp}
\newcolumntype{C}[1]{>{\PreserveBackslash\centering}p{#1}}
\newcolumntype{R}[1]{>{\PreserveBackslash\raggedleft}p{#1}}
\newcolumntype{L}[1]{>{\PreserveBackslash\raggedright}p{#1}}

\newcolumntype{I}{!{\vrule width 1pt}}
\newlength\savedwidth

\def\subjclass#1{{\renewcommand{\thefootnote}{}%
		\footnote{\emph{Mathematics Subject Classification (2020):} #1}}}

\begin{document}
	
	
	\baselineskip=15pt
	
	
	\titlerunning{  }
	
	\title{
	Chaos in contact Hamilton-Jacobi equations
	}
	
	\author{Kaizhi Wang \and Jun Yan \and Kai Zhao}

	\date{\today}
	
	\maketitle

	\address{Kaizhi Wang: School of Mathematical Sciences, CMA-Shanghai, Shanghai Jiao Tong University, Shanghai 200240, China; \email{kzwang@sjtu.edu.cn}
		\and Jun Yan: School of Mathematical Sciences, Fudan University, Shanghai 200433, China;
		\email{yanjun@fudan.edu.cn}
		\and
		Kai Zhao:  School of Mathematical Sciences, Key Laboratory of Intelligent Computing and Applications (Ministry of Education), Tongji University, Shanghai 200092, China;
		\email{zhaokai93@tongji.edu.cn}}

	\begin{abstract}
		This paper focuses on the dynamics of  a simple but typical contact Hamilton-Jacobi equation
		\[
		w_t(x,t)+\frac{1}{2}w_x^2(x,t)+V(x)+\lambda w(x,t)=0,\quad x\in\mathbf{T},\quad t\in[0,+\infty), 
		\]
		where $V(x)$ is a smooth Morse function on the unit circle $\mathbf{T}$, and  $\lambda$ is a negative real number. When 
		\[
	\lambda<\lambda_1:=-2 \sqrt{\max_{x\in \mathbf{T}} V''(x)},
		\]
		we prove that for any positive real number,  there exist infinitely many time-periodic viscosity solutions of the equation with this positive real number as their fundamental period. Furthermore, we verify that the semiflow $\{T^-_t\}_{t\geqslant 0}$  on the infinite-dimensional space $C(\T,\R)$ generated by viscosity solutions of the equation  exhibits complexity in the sense of Devaney chaos. More precisely, for any $\mathcal{T}>0$, there exists a 		
		subset  $\mathfrak{F}_\mathcal{T}\subset C(\mathbf{T},\R)$ such that $(\mathfrak{F}_\mathcal{T}, T^-_\mathcal{T})$ is  topologically conjugate to the symbolic dynamical system $(\Sigma_2,\sigma)$.

		
	\end{abstract}

\tableofcontents

\section{Introduction} 
\subsection{Motivation and main results}

We consider the contact Hamilton-Jacobi equation of the following form:
\begin{align}\label{DHJ}\tag{$\mathrm{E_D}$}
	w_t(x,t)+\frac{1}{2}w_x^2(x,t)+V(x)+\lambda w(x,t)=0,\quad x\in\mathbf{T},\quad t\in[0,+\infty), 
\end{align}
where $V(x)$ is a smooth Morse function on the unit circle $\mathbf{T}$, and  $\lambda<0$ is a constant. We refer to \eqref{DHJ} as a negative-discount mechanical Hamilton-Jacobi equation. 

The Hamilton-Jacobi equation grew out of Hamilton's dynamical essays of
1834 and 1835 and Jacobi's subsequent reformulation and extension.
Hamilton transferred to dynamics the characteristic function method
that he had developed in geometrical optics and introduced the principal function. Later,  Jacobi's analysis revealed that the principal function satisfies a fundamental first-order partial differential equation
\[
w_t(x,t)+\frac12|w_x(x,t)|^2+V(x)=0,\quad x\in\mathbf{R}^3,\quad t\in[0,+\infty), 
\]
which subsequently became known as the Hamilton-Jacobi equation \cite[(4.1.12)]{NF}. 
This equation originates from conservative mechanics, with celestial mechanics providing one of its major motivations and applications. We now return to equation \eqref{DHJ}, which can be viewed as a natural extension of the classical mechanical Hamilton-Jacobi equation to the contact setting. The additional linear dependence on the action variable places the equation within the formalism of contact Hamiltonian systems, which naturally  offer a setting for describing non-conservative dynamics. In particular, the linear term $\lambda w$ with $\lambda<0$ induces an  anti-dissipative mechanism in the associated contact Hamiltonian dynamics.

The development of the viscosity solution theory \cite{CL} provides a suitable framework for investigating the global existence, uniqueness, stability and other properties of solutions to first-order Hamilton-Jacobi equations.
 In our previous work \cite{WYZ23,WYZ25}, we carried out some research on time-periodic solutions of contact Hamilton-Jacobi equations; see Sect. \ref{sect:1.2} for details.  
To the best of the authors' knowledge, the existence of time-periodic viscosity solutions with arbitrary prescribed positive fundamental period for first-order contact Hamilton-Jacobi equations has not been previously established. Moreover, the chaotic dynamical behaviors of viscosity solutions, such as Li-Yorke \cite{LiYork} chaos and Devaney chaos \cite{D1989}, have not been investigated in this context. 
In this paper, we will study the above two aspects for equation \eqref{DHJ}, aiming to reveal the complex dynamical structures exhibited by certain viscosity solutions and further characterize the intrinsic meaning of such complexity from the perspective of chaos theory.

Let 
\begin{align}\label{0-4}
\lambda_1:=-2 \sqrt{\max_{x\in \mathbf{T}} V''(x)} .
\end{align}
The first main result is stated as follows.
\begin{Result}\label{thm:2}  
	For any $\lambda<\lambda_1$ and any $\mathcal{T}>0$, there exist uncountably infinitely many  $\mathcal{T}$-periodic viscosity solutions of equation \eqref{DHJ} with fundamental period 	$\mathcal{T}$.
\end{Result}

Since the set of periods of periodic solutions of equation \eqref{DHJ} covers the entire positive real half-line, chaotic phenomena can be conjectured to arise in the system. The second objective of this paper is to rigorously verify the existence of chaotic phenomena for the equation under investigation.
Before stating the second main result, we briefly recall some basic facts about classical symbolic dynamical systems.
Let $A=\{0,1\}$ be the binary alphabet. The symbol space is defined by
\[
\Sigma_2 := \Big\{ s = (\cdots, s_{-2}, s_{-1}, s_0, s_1, s_2, \cdots)\ \big|\ s_i \in A \Big\}.
\]
An element of $\Sigma_2$ is a bi-infinite binary sequence. Equipped with the product topology, $\Sigma_2$ is a compact metric space. 
A compatible metric is given by
\[
d(s,t)=\sum_{i\in\mathbf{Z}}
\frac{|s_i-t_i|}{2^{|i|}}.
\]
The shift map $
\sigma:\Sigma_2\rightarrow\Sigma_2
$
is defined by
\[
(\sigma(s))_i=s_{i+1},
\qquad i\in\mathbf Z .
\]
The pair $(\Sigma_2,\sigma)$  
is a symbolic dynamical system, known as the full two-sided binary shift.

Let $C(\mathbf{T},\mathbf{R})$ denote the space of continuous functions on $\mathbf{T}$ with the usual uniform topology defined by the supremum norm 	 $\| \cdot \|_\infty$. The viscosity solutions of \eqref{DHJ} can be represented by a semigroup of operators $\{T^-_t\}_{  t \geqslant 0}: C(\mathbf{T},\mathbf{R})\to C(\mathbf{T},\mathbf{R})$, i.e., for any $\varphi\in C(\mathbf{T},\mathbf{R})$, the function 
\[
w_{\varphi}(x,t):= T^-_t\varphi(x),\quad x\in\mathbf{T},\quad t\in[0,+\infty), 
\] is the unique viscosity solution of \eqref{DHJ} with $w_{\varphi}(x,0)= \varphi(x)$. This semigroup forms a semiflow on the infinite-dimensional space $C(\mathbf{T},\mathbf{R})$. Here, $\{T^-_t\}_{ t \geqslant 0}$  is called the backward solution semigroup. It applies not only to equation \eqref{DHJ} but also to more general contact Hamilton-Jacobi equations, as will be explained in Sect. 2.

The second main result  resolves the aforementioned conjecture regarding chaos.
\begin{Result}\label{thm:TC}
	For any $\lambda<\lambda_1$ and any $\mathcal{T}>0$, there exists a   compact $T_{\mathcal{T}}^-$-invariant subset   $\mathfrak{F}_\mathcal{T}\subset C(\mathbf{T},\R)$ such that $ T^-_\mathcal{T}\Big|_{\mathfrak{F}_\mathcal{T}}$ is  topologically conjugate to  $\sigma$.
\end{Result} 

 Recall that  any continuous Devaney chaotic map on a compact metric space is necessarily Li-Yorke chaotic \cite{HY-2002}. Since the full two-sided binary shift  over $A$ satisfies all conditions for Devaney chaos--namely topological transitivity and density of periodic points--it immediately possesses an uncountable scrambled set in the sense of Li-Yorke. Accordingly, the shift map exhibits the characteristic chaotic behavior that infinitely many pairs of distinct orbits repeatedly approach arbitrarily close and separate uniformly apart under forward iteration. Thus, one can deduce the following result directly.
 
\begin{corollary}\label{thm:apply-1-1}
	Assume $\lambda<\lambda_1$. 
	Then for any $\mathcal{T}>0$, there hold
	\begin{itemize}
		\item[(1)]  $ (\mathfrak{F}_\mathcal{T},T^-_\mathcal{T})$ is  Devaney chaotic. More precisely, 
		\begin{enumerate}
			\item[(a)] The set of periodic points of  $T^-_\mathcal{T}$  is dense in \(\mathfrak{F}_{\mathcal{T}}\), i.e.,
			$$
			\mathrm{cl}\big({\operatorname{Per}(T^-_\mathcal{T})}\big) = \mathfrak{F}_{\mathcal{T}},
			$$
			where $\mathrm{cl}(\cdot)$ stands for the closure of a set. 
			\item[(b)] \(T^-_\mathcal{T}\) has a dense orbit  in \(\mathfrak{F}_{\mathcal{T}}\), i.e., 
			$$
		  \exists  \, \varphi_0\in  \mathfrak{F}_{\mathcal{T}} , \quad \text{such that } \quad  \mathrm{cl} \big( \{ T^-_{n\mathcal{T}} \varphi_0| n\geqslant 0 \} \big)  = \mathfrak{F}_{\mathcal{T}},
			$$ 
		 or equivalently, there exists \(\varphi_0 \in   \mathfrak{F}_{\mathcal{T}} \) such that for any $\varphi\in \mathfrak{F}_{\mathcal{T}}$ and any $\epsilon>0$, there exists $n(\varphi,\epsilon)\in \mathbf{N}$ such that 
			$$
			\| T^-_{n\mathcal{T}}\varphi_0(x)-\varphi(x)  \|_\infty=\| w_{\varphi_0}(x, n \mathcal{T}  ) - \varphi(x)\|_\infty<\epsilon. 
			$$
		\end{enumerate}   
		\item[(2)] $ (\mathfrak{F}_\mathcal{T},T_\mathcal{T}^-)$ is Li-Yorke chaotic.  More precisely,  there exists an uncountable set $\mathfrak{Y}_\mathcal{T}  \subset \mathfrak{F}_{\mathcal{T}}$  such that for any $\varphi$, $\psi \in  \mathfrak{Y}_\mathcal{T}$ with $\varphi\neq\psi$, 
		\[
		\liminf_{n \to +\infty}  \|w_\varphi(x, n\mathcal{T}) -w_\psi(x, n\mathcal{T}) \|_\infty = 0, \quad \limsup_{n \to +\infty}  \|w_\varphi(x, n\mathcal{T}) -w_\psi(x, n\mathcal{T})  \|_\infty>0.
		\]
	\end{itemize}
\end{corollary}

\subsection{Two important auxiliary results}\label{sect:1.2}
To obtain the above main results, we need to establish two important technical theorems. These results not only play a key role in the proofs of the main results but also possess independent mathematical significance.

Throughout this paper, $M$ always denotes a smooth connected closed (compact, without boundary) manifold.
We choose, once and for all, a $C^\infty$ Riemannian metric $g$ on $M$. Let $TM$ and $T^*M$ denote the tangent and cotangent bundle of $M$ respectively. 
Let $H(x,p,u):T^*M\times\R\to\R$ be a $C^\infty$ function satisfying 
 the following conditions
\begin{itemize}
	\item [\bf(H1)] $\frac{\partial^2 H}{\partial p^2} (x,p,u)>0$ for each $(x,p,u)\in  T^*M \times\R$;
	\item  [\bf(H2)] for each $(x,u)\in  M\times\R$, $H(x,p,u)$ is superlinear in $p$;
	\item [\bf(H3)] there is a constant $\kappa>0$, such that
	$$
	\Big| \frac{\partial H}{\partial u}(x, p,u) \Big|\leqslant  \kappa ,\quad \forall (x,p,u)\in T^*M \times\R.
	$$
\end{itemize}

The corresponding evolutionary contact Hamilton-Jacobi equation reads
\begin{equation}\label{eq:HJe}\tag{E}
	w_t(x,t) +  H(x,w_x(x,t), w(x,t))=0, \quad (x,t)\in M \times [0,+\infty),
\end{equation}
and the stationary contact Hamilton-Jacobi equation is 
\begin{equation}\label{eq:HJs}\tag{S}
	H(x, \nabla u(x), u(x))=0, \quad x\in M.
\end{equation}
It is clear that equation \eqref{DHJ} is a specific case of \eqref{eq:HJe}, where 
$
H(x,p,u)=\frac{1}{2}p^2 +V(x) +\lambda u
$
satisfies (H1)-(H3).

We first recall several known results concerning the weak KAM theory for contact Hamilton-Jacobi equations. The relevant definitions and detailed discussions will be provided in Sect. 2. 
Denote by $\mathcal{S}^-$ (resp. $\mathcal{S}^+$) the set of all backward (resp. forward) weak KAM solutions of \eqref{eq:HJs}. Under assumptions (H1)-(H3), backward weak KAM solutions and viscosity solutions are the same. For any $u_+\in \mathcal{S}^+$, the uniform limit
\begin{align}\label{0-5}
u_-(x):= \lim_{t\to +\infty} T_t^- u_+(x)
\end{align}
exists and  $u_-\in\mathcal{S}^-$ \cite[Proposition 11]{WY2021}. $\mathcal{S}^+\neq\emptyset$ if and only if 0 belongs to the admissible set of equation \eqref{eq:HJs}. \cite[Theorem B]{WY2021} provided a characterization of the structure of the admissible set. Note that $u_\pm$ are Lipschitz and thus are differentiable almost everywhere.
Let 
\begin{align}\label{0-6}
\Lambda_{u_\pm}:= \mathrm{cl}\Big\{\big(x,\nabla u_\pm(x),u_\pm(x)\big)\ \big|\ x \in \mathcal{D}(u_\pm)\Big\},
\end{align}
where $\mathcal{D}(u_\pm) $ denotes the set of all points of differentiability of $u_\pm$. We call $\Lambda_{u_\pm}$  the 1-graph of $u_{\pm}$. 
Define 
\begin{align}\label{0-7}
N_{u_+}:=\Lambda_{u_-} \cap \Lambda_{u_+}.
\end{align}
Let $\Phi^H_t$ denote the local flow of  
\begin{equation} \label{ch}\tag{CHS}
	\left\{
	\begin{aligned}
		\dot x&=\frac{\partial H }{\partial p}(x,p,u),\\
		\dot p &=-\frac{\partial H }{\partial x}(x,p,u)-\frac{\partial H }{\partial u}(x,p,u) \cdot p, \quad (x,p,u)\in T^*M \times \R, \\ 
		\dot u&=\frac{\partial H }{\partial p}(x,p,u) \cdot p-H(x,p,u).
	\end{aligned}
	\right.
\end{equation}

We now provide a sufficient condition for the existence of time-periodic viscosity solutions to  equation \eqref{eq:HJe}.
\begin{theorem}\label{thm:1}
	Assume (H1)-(H3). For any $\mathcal{T}>0$, if there are $u_+\in \mathcal{S}^+$ and a nonempty closed subset $ S \subset N_{u_+} $ such that
	\begin{itemize}
		\item [(a)] there holds
		\begin{equation}\label{eq:thm:1-a}
			\Phi^H_\mathcal{T} S=S \quad \text{and}  \quad  \Phi^H_t S \neq S, \quad \forall \, t\in  (0,\mathcal{T});
		\end{equation}	
		\item [(b)] there exists a $\mathcal{T}$-periodic viscosity subsolution $w(x,t)$ of  \eqref{eq:HJe} with 
		\[
		w(x,t)\geqslant u_+(x), \quad \forall (x,t)\in M\times \R,
		\]
		and
		$$
		\Big\{x\in M\ |\ w(x,0)=u_+(x)\Big\} = \pi_x S,
		$$
	\end{itemize}
where $\pi_x: T^*M\times\R\to M$ denotes the canonical projection. Then  \eqref{eq:HJe} admits a time-periodic viscosity solutions with fundamental period $\mathcal{T}$.
Furthermore, if condition (a) is strengthened to the following condition:
	\begin{itemize}
 	\item [(a')]    there exists a  closed proper subset $\mathcal{B} $ of $S$ such that
	\end{itemize}
		\begin{equation}\label{eq:thm:1-a+}
			 	\Phi^H_\mathcal{T} S=S \quad \text{and}  \quad  \Phi^H_t S \cap S=\mathcal{B} , \quad \forall \, t\in  (0,\mathcal{T}),
		\end{equation}	
then  \eqref{eq:HJe} admits  uncountably  infinitely  many time-periodic viscosity solutions with fundamental period $\mathcal{T}$.
\end{theorem}
%
%
%
%

We refer to $S$ in Theorem \ref{thm:1} as a $\mathcal{T}$-periodic invariant set. The proof of Main Result \ref{thm:2} is based on the above theorem. We next recall several related results in this direction.
\begin{remark}[Existence and multiplicity results for periodic viscosity solutions of \eqref{eq:HJe}]\label{re1}
	 Let $w_\varphi(x,t)$ denote the unique viscosity solution of \eqref{eq:HJe} with $w_\varphi(x,0)=\varphi(x)$. 
	\begin{itemize}
		\item [(I)] (The classical case and the monotone increasing case: $\frac{\partial H}{\partial u}=0$,   $\frac{\partial H}{\partial u}\geqslant 0$). When the Hamiltonian does not depend on $u$, $w_\varphi(x,t)$ either converges to a viscosity solution of \eqref{eq:HJs} or diverges to $\pm\infty$ according to the sign of the Ma\~n\'e critical value of the Hamiltonian as $t\to+\infty$  \cite{f98}. There exist no periodic viscosity solutions. When $\frac{\partial H}{\partial u}\geqslant 0$, the situation is qualitatively similar \cite{S}.
		\item [(II)] (The monotone decreasing case: $-\kappa\leqslant \frac{\partial H}{\partial u}\leqslant-\delta<0$). In this case, there exists a unique forward weak KAM solution $u_+$ of \eqref{eq:HJs}. The asymptotic behavior of $w_\varphi(x,t)$ is determined by the relative position
		between the initial datum $\varphi$ and $u_+$. 
		More precisely, the graph of $\varphi$ touches the graph of $u_+$ from above, that is, 
		\begin{align}\label{0-1}
		 \min_{x\in M}(\varphi(x)-u_+(x))=0
		\end{align}
		 if and only if $w_\varphi(x,t)$ is bounded on $M\times[0,+\infty)$. When this touching relation between the graph of $\varphi$ and that of $u_+$ fails to hold, $w_\varphi(x,t)$ diverges to either \(+\infty\) or \(-\infty\) as $t\to+\infty$. See \cite{WWY3} for details. Therefore, all possible dynamical complexities can only occur in case \eqref{0-1}.
		 \item [(III)] (The 1-dimensional monotone decreasing case: $M=\T$,  $-\kappa\leqslant \frac{\partial H}{\partial u}\leqslant-\delta<0$).
		  Assume 
		 \begin{align}\label{0-2}
		 \frac{\partial H}{\partial p}(x,p,u)\neq 0,\qquad
		 \forall (x,p,u)\in\Lambda_{u_+}.
		 \end{align}	
		 This condition ensures that the contact Hamiltonian system \eqref{ch} has no equilibrium points on $\Lambda_{u_+}$. Under this assumption, one can prove that
$\Lambda_{u_+}$ is a periodic orbit of the contact Hamiltonian system \eqref{ch}, whose period is denoted by $\mathfrak{T}$. The authors proved in \cite[Theorem 1.1, Theorem 1.2]{WYZ23} that (i) For any $n\in\mathbf{N}$, the semiflow $\{T^-_t\}_{t\geqslant0}$ admits uncountably infinitely many periodic orbits with period $\frac{\mathfrak{T}}{n}$. (ii) Starting from any initial datum $\varphi$ satisfying \eqref{0-1}, either $T^-_t\varphi$ converges to a periodic orbit with period $\frac{\mathfrak{T}}{n}$, or  $\varphi$ itself belongs to a periodic orbit with period $\frac{\mathfrak{T}}{n}$, where $n$ is some positive integer.
\item [(IV)]  (The high-dimensional monotone decreasing case: $M=\T^n$, $H=H(p,u)$,   $-\kappa\leqslant \frac{\partial H}{\partial u}\leqslant-\delta<0$). The strictly monotone decreasing condition guarantees the existence of a unique constant 
$c\in\mathbf{R}$ such that $H(0,c)=0$. It was proved in \cite[Theorem 1.1]{WYZ25} that \eqref{eq:HJe}  admits a $\mathcal{T}$-periodic viscosity solution if and only if $\mathcal{T}\in D$, where $D:=\{|A|^{-1}\ |\  A=k_1\omega_1+\cdots+k_n\omega_n\neq0,\ 
(k_1,\cdots,k_n)\in\mathbf{Q}^n\}$, and $
\omega=(\omega_1,\cdots,\omega_n):=\frac{\partial H}{\partial p}(0,c). 
$
When $\omega\neq0$, the set $D$ is a dense subset of 
$[0,+\infty)$; while when $\omega=0$,  $D=\emptyset$.
	\end{itemize}
\end{remark}

In the following two remarks, we will discuss the relationship between the results presented in the above remark and those established in this paper.
\begin{remark}[Relationship between Theorem \ref{thm:1} and results obtained in \cite{WYZ23,WYZ25}] We point out that, with a suitable choice of the set $S$ and the viscosity subsolution $w(x,t)$ in Theorem \ref{thm:1} of the present paper, \cite[Theorem 1.1]{WYZ23} and   the sufficiency direction in \cite[Theorem 1.1]{WYZ25} follow immediately as special cases of Theorem \ref{thm:1}.  
\end{remark}

 \begin{remark}[Relationship between Main Result \ref{thm:2} and results obtained in \cite{WYZ23}]
	Equation \eqref{DHJ} studied in this paper satisfies the dimensional assumption and the monotone decreasing condition required in (III)  of the above remark, but fails to satisfy condition \eqref{0-2}. In fact, we will prove later that the contact Hamiltonian system associated with \eqref{DHJ} possesses equilibrium points on $\Lambda_{u_+}$. Consequently, the result stated in (III), which relies on the absence of equilibrium points on $\Lambda_{u_+}$, is not applicable to  \eqref{DHJ}.
\end{remark}

We now turn to the second key auxiliary theorem, which concerns the stationary equation associated with equation \eqref{DHJ}
\begin{align}\label{0-3}\tag{$\mathrm{S_D}$}
	\frac12(u'(x))^2+V(x)+\lambda u(x)=0,\quad x\in\T,	
\end{align}
which is a special case of equation \eqref{eq:HJs}. Since $\lambda<0$ throughout this paper, the forward weak KAM solution of equation \eqref{0-3} is unique. Let $\lambda_1<0$ be as in \eqref{0-4}.
\begin{theorem}\label{thm:2-}  If $\lambda<\lambda_1$, then the unique forward weak KAM solution $u_+$ of \eqref{0-3} 
is of class $C^{1,1}$. Moreover, it is a classical solution of \eqref{0-3}.	
\end{theorem}
This result is crucial for understanding the structure of $\Lambda_{u_+}$. In this case, $u_-=u_+$, where $u_-$ is defined in \eqref{0-5}, and thus $\Lambda_{u_+}=N_{u_+}$.

\begin{remark}
	Theorem \ref{thm:2-} is an auxiliary result, which we combine with the dynamical structure on \(\Lambda_{u_+}\) to prove Main Result 1 and 2.
\end{remark}

\subsection{Further discussions on the main results}
 
Through our investigation, the reversibility of $h$ with respect to $p$ plays an important role in the dynamical mechanism underlying our proofs of Main Result 1 and 2.
In some examples without this reversibility property, the long-time behavior of viscosity solutions does not exhibit such complexity, even when $\lambda<0$ and the absolute value of $\lambda$ is sufficiently large. Consider the following example,
\[
H(x,p,u)=\frac12p^2+p+\lambda u,\quad \lambda<0.
\]
Since $u_0=0$ is a classical solution of the corresponding stationary equation
\[
\frac12(u'(x))^2+u'(x)+\lambda u(x)=0,
\]
then the unique forward weak KAM solution $u_+=u_0$ and $\Lambda_{u_+}=\{(x,0,0)\ |\ x\in\T\}$. Notice that for any $(x,0,0)\in\Lambda_{u_+}$, $\frac{\partial H}{\partial p}(x,0,0)=1\neq 0$.  Therefore, this equation satisfies all the assumptions in (III) of Remark \ref{re1}. As discussed in (III), the long-time behavior of viscosity solutions to this equation is relatively simple whenever $\lambda$ is sufficiently negative, and the complex dynamical phenomena described in Main Result \ref{thm:2} and \ref{thm:TC} do not arise. 
This example shows that a negative discount
rate by itself does not account for the complex dynamics obtained in the present paper.


The main results obtained in this paper suggest that the long-time complexity of Hamilton-Jacobi equations is closely tied to the dynamical structure of the associated contact Hamiltonian flow. In the one-dimensional setting considered in this paper, the relevant invariant set admits a description in terms of equilibria and heteroclinic connections, which nevertheless already produces full symbolic dynamics in solution semiflow $(C(M,\R),T_t^-) $. In higher dimensions, contact Hamiltonian systems may admit a much richer variety of invariant structures. It is therefore natural to expect viscosity solutions to exhibit chaotic dynamics in a broader range of settings. We shall present our results in this direction in a forthcoming companion paper. Understanding how finite-dimensional contact dynamics are transferred to the infinite-dimensional Hamilton-Jacobi solution semiflow is an interesting direction for future research.

For classical references concerning complex dynamical behaviors of PDEs or infinite-dimensional dynamical systems, see for example \cite{CF,HL,LL,RT,Temam88} and references therein. For an excellent monograph on viscosity solution theory for Hamilton-Jacobi equations, see \cite{T}. This paper is concerned with problems closely connected to the dynamics of contact Hamiltonian systems, with a particular focus on discount Hamiltonian systems. For recent developments in this area, refer to \cite{AA,AFR,MS,MS1} and references therein. 

\medskip

The remainder of the paper is organized as follows. Sect. 2 is devoted to preliminaries, where we present weak KAM type results for contact Hamiltonian systems and contact Hamilton-Jacobi equations. Sect. 3 provides the proof of Theorem \ref{thm:1}. Sect. 4 proves Theorem \ref{thm:2-}. Sect. 5 and 6 are dedicated to the proofs of Main Result  \ref{thm:2} and Main Result  \ref{thm:TC}, respectively.

\section{Preliminaries}
All technical tools used in the subsequent proofs of this paper are taken from this section. Let $H(x,p,u):T^*M\times\R\to \R$ be a smooth function satisfying (H1)-(H3). 
The associated Lagrangian is defined by
$$
L(x,\dot x,u):=\sup_{p\in T_x^*M} \big\{ \langle \dot x, p\rangle_x -H(x,p,u) \big\},\quad \forall (x,\dot{x},u)\in TM\times\R,
$$
where $\langle \cdot , \cdot\rangle_x$ denotes the canonical pairing between the tangent space $T_x M$ and the cotangent space $T_x^*M$.  
It is direct to check that $L$ is strictly convex and superlinear in $\dot x$ and Lipschitz in $u$. Most of the results in this section can be found in \cite{WWY,WWY1,WWY2,WWY3}.  We only review some basic facts concerning the variational principle, action functions, solution semigroups for contact Hamiltonian systems, as well as the notion of weak KAM solutions, which will be used throughout this paper. For more detailed treatments on these topics, we refer to the references cited above.

\begin{proposition}(Variational principle, \cite[Theorem A]{WWY})\label{IVP}
	For any given $x_0\in M$, $u_0\in\mathbf{R}$, there exists a  continuous functions $h_{x_0,u_0}(x,t)$  defined on $M\times(0,+\infty)$ satisfying	
	\begin{align}\label{2-1}
		h_{x_0,u_0}(x,t)&=u_0+\inf_{\substack{\gamma(0)=x_0 \\  \gamma(t)=x} }\int_0^tL\big(\gamma(\tau),\dot{\gamma}(\tau),h_{x_0,u_0}(\gamma(\tau),\tau)\big)d\tau,
	\end{align}
	where the infimum is taken among the Lipschitz continuous curves $\gamma:[0,t]\rightarrow M$. 
	Moreover, the infimum in (\ref{2-1}) can be achieved. 
	If $\gamma_1$ is a curve achieving the infimum, then $\gamma_1$ is  of class $C^1$.
	Let 
	\begin{align*}
		x_1(s)&:=\gamma_1(s),\qquad u_1(s):=h_{x_0,u_0}(\gamma_1(s),s),\qquad  p_1(s):=\frac{\partial L}{\partial \dot{x}}(\gamma_1(s),\dot{\gamma}_1(s),u_1(s)).
	\end{align*}
	Then $(x_1(s),p_1(s),u_1(s))$  satisfies equations \eqref{ch} with 
	\begin{align*}
		x_1(0)=x_0, \quad x_1(t)=x, \quad \lim_{s\rightarrow 0^+}u_1(s)=u_0.
	\end{align*}
\end{proposition}

\begin{proposition}(Properties of  action function  $h_{\cdot,\cdot}(\cdot,\cdot)$,\,\cite[Theorem D]{WWY},\cite[ Proposition 3.2, 3.3]{WWY1})\label{pr-af} \ 
	\begin{itemize}
		\item [(1)] (Lipschitz continuity).
		The function $(x_0,u_0,x,t)\mapsto h_{x_0,u_0}(x,t)$ is  Lipschitz  continuous on $M\times[a,b]\times M\times[c,d]$ for all real numbers $a$, $b$, $c$, $d$
		with $a<b$ and $0<c<d$.
		\item [(2)] (Markov property).
		Given $x_0\in M$, $u_0\in\mathbf{R}$, 
		\[
		h_{x_0,u_0}(x,t+s)=\inf_{y\in M}h_{y,h_{x_0,u_0}(y,t)}(x,s)
		\]
		for all  $s$, $t>0$ and all $x\in M$.
		\item [(3)] (Minimality).
		Given $x_0$, $x\in M$, $u_0\in\mathbf{R}$ and $t>0$, let
		$S^{x,t}_{x_0,u_0}$ be the set of the solutions $(x(s),p(s),u(s))$ of (\ref{ch}) on $[0,t]$ with $x(0)=x_0$, $x(t)=x$, $u(0)=u_0$.
		Then
		\[
		h_{x_0,u_0}(x,t)=\inf\{u(t)\, | \, (x(s),p(s),u(s))\in S^{x,t}_{x_0,u_0}\}, \quad \forall (x,t)\in M\times(0,+\infty).
		\] 
	\end{itemize}
\end{proposition}

Let us recall the notion of the backward solution semigroup of \eqref{eq:HJe}. Define a semigroup of nonlinear operators $\{T^-_t\}_{t\geqslant 0}$ from $C(M,\mathbf{R})$ to itself as follows. For each $\varphi\in C(M,\mathbf{R})$, denote by $(x,t)\mapsto T^-_t\varphi(x)$ the unique continuous function on $ (x,t)\in M\times[0,+\infty)$ such that
\begin{equation*}\label{eq:semigroup}
	T^-_t\varphi(x)=\inf_{\gamma}\left\{\varphi(\gamma(0))+\int_0^tL(\gamma(\tau),\dot{\gamma}(\tau),T^-_\tau\varphi(\gamma(\tau)))d\tau\right\},
\end{equation*}
where the infimum is taken among the absolutely continuous curves $\gamma:[0,t]\to M$ with $\gamma(t)=x$.  It was  proved  in \cite{WWY1} that the function $(x,t)\mapsto T^-_t\varphi(x)$ is a viscosity solution of \eqref{eq:HJe} with initial condition $w(x,0)=\varphi(x)$. Similarly, one can define another semigroup of operators $\{T^+_t\}_{t\geq 0}$, called the forward solution semigroup 
by
\begin{equation*}
	T^+_t\varphi(x)=\sup_{\gamma}\left\{\varphi(\gamma(t))-\int_0^tL(\gamma(\tau),\dot{\gamma}(\tau),T^+_{t-\tau}\varphi(\gamma(\tau)))d\tau\right\},
\end{equation*}
where the supremum is taken among the absolutely continuous curves $\gamma:[0,t]\to M$ with $\gamma(0)=x$.

\begin{proposition}(Properties of the backward solution semigroup I,\,\cite[Proposition 4.2, 4.3, Corollary 4.1]{WWY1},\cite[Lemma 5.2]{WYZ25})\label{pr-sg}
	Let $\varphi$, $\psi\in C(M,\R)$. 
	\begin{itemize}
		\item [(1)](Monotonicity). If $\psi<\varphi$, then $T^{-}_t\psi< T^{-}_t\varphi$, $\forall t\geqslant 0$.   If $\psi\leqslant \varphi$, then $T^{-}_t\psi\leqslant T^{-}_t\varphi$, $\forall t\geqslant 0$. 
		\item [(2)](Lipschitz continuity). The function $(x,t)\mapsto T^{-}_t\varphi(x)$ is locally Lipschitz on $M\times (0,+\infty)$.
		\item[(3)]($e^{\kappa t}$-expansiveness). $\|T^{-}_t\varphi-T^{-}_t\psi\|_\infty\leqslant e^{\kappa t}\cdot\|\varphi-\psi\|_\infty$,  $\forall t\geqslant 0$.
		\item[(4)] (Representation formula). For each  $\varphi\in C(M,\R)$,	
			$T^-_t\varphi(x)=\inf_{y\in M}h_{y,\varphi(y)}(x,t)$ for any  $\forall (x,t)\in M\times(0,+\infty)$.		
		\item[(5)] (Semigroup). $\{T^{-}_t\}_{t\geqslant 0}$ is a  one-parameter semigroup of operators. For all $x_0$, $x\in M$, all $u_0\in\mathbf{R}$ and all $s$, $t>0$, 	$
			T^-_sh_{x_0,u_0}(x,t)=h_{x_0,u_0}(x,t+s)$,\quad  $T^-_{t+s}\varphi(x)=\inf_{y\in M}h_{y,T^-_s\varphi(y)}(x,t)$.
			\item[(6)] (Inf-preserving)
			Let $\{\varphi_i\}_{i\in I}$ be a family of continuous functions on $M$.  If $\displaystyle \inf_{i\in I} \varphi_i(x)$  is  continuous  on $M$, then for each $t>0$, 	 
	$$
	\inf_{i\in I} T_t^{-} \varphi_i (x)=T_t^{-} \big( \inf_{i\in I} \varphi_i(x) \big), \quad \forall x\in M.
	$$
	\end{itemize}
\end{proposition}

\begin{definition}[Weak KAM solution]
	\label{bwkam}
	A function $u\in C(M,\R)$ is called a backward weak KAM solution of \eqref{eq:HJs} if
	\begin{itemize}
		\item [(1)] for each continuous piecewise $C^1$ curve $\gamma:[t_1,t_2]\rightarrow M$, we have
		\begin{align}\label{do}
			u(\gamma(t_2))-u(\gamma(t_1))\leqslant\int_{t_1}^{t_2}L(\gamma(s),\dot{\gamma}(s),u(\gamma(s)))ds;
		\end{align}
		\item [(2)] for each $x\in M$, there exists a $C^1$ curve $\gamma:(-\infty,0]\rightarrow M$ with $\gamma(0)=x$ such that
		\begin{align}\label{cali1}
			u(x)-u(\gamma(t))=\int^{0}_{t}L(\gamma(s),\dot{\gamma}(s),u(\gamma(s)))ds, \quad \forall t<0.
		\end{align}
	\end{itemize}
	
	Similarly, 	a function $v\in C(M,\R)$ is called a forward weak KAM solution of  \eqref{eq:HJs} if it satisfies (1) and  
	for each $x\in M$, there exists a $C^1$ curve $\gamma:[0,+\infty)\rightarrow M$ with $\gamma(0)=x$ such that
	\begin{align}\label{cali2}
		v(\gamma(t))-v(x)=\int_{0}^{t}L(\gamma(s),\dot{\gamma}(s),v(\gamma(s)))ds,\quad \forall t>0.
	\end{align}
	We call curves satisfying \eqref{cali1} (resp. \eqref{cali2}),  $(u,L,0)$-calibrated curves (resp. $(v,L,0)$-calibrated curves). We use $\mathcal{S}^-$ (resp. $\mathcal{S}^+$) to denote the set of all backward (resp. forward) weak KAM solutions.
\end{definition}
There is a large body of interesting work on weak KAM theory, see for instance \cite{Fat-b,Figalli,I,Rifford,Zavidovique}, and on Aubry-Mather theory, see \cite{Bernard,Sorrentino}.

\begin{proposition}(Properties of the backward solution semigroup II,\,\cite[Proposition 2.7]{WWY2},\cite[Proposition 2.5]{RWY})\label{pr-fix}\ 
	\begin{itemize}
		\item $u\in\mathcal{S}^-$ if and only if $T^-_tu=u$ for all $t\geqslant 0$.
		\item $u\in\mathcal{S}^+$ if and only if $T^+_tu=u$ for all $t\geqslant 0$.
		\item If $u_+\in\mathcal{S}^+$, then  $u_-:=\lim_{t\to +\infty} T_t^-u_+$ exists and $u_-\in\mathcal{S}^-$.
	\end{itemize}
\end{proposition}

\medskip

Recall that $\Phi_t^H$ denote the local flow of \eqref{ch}.
\begin{definition}[Globally minimizing curve]\label{def:globally+semi-static}
	A curve $(x(\cdot),u(\cdot)):\mathbf{R}\to M\times\mathbf{R}$ is called globally minimizing, if it is locally Lipschitz and
	for each $t_1$, $t_2\in\mathbf{R}$ with $t_1< t_2$, there holds
	\begin{align}\label{3-1}
		u(t_2)=h_{x(t_1),u(t_1)}(x(t_2),t_2-t_1).
	\end{align}
	A curve $(x(\cdot),u(\cdot)):\mathbf{R}\to M\times\mathbf{R}$ is called semi-static, if it is globally minimizing and for each $t_1$, $t_2\in\mathbf{R}$ with $t_1\leqslant t_2$, there holds
	\begin{equation}\label{3-3}
		u(t_2)=\inf_{s>0}h_{x(t_1),u(t_1)}(x(t_2),s).
	\end{equation}	
\end{definition}

\begin{proposition}(\cite[Proposition 3.1]{WWY2})\label{pr22}
	If a curve $(x(\cdot),u(\cdot)):\mathbf{R}\to M\times\mathbf{R}$ is  globally minimizing, then $x(t)$	is of class $C^1$. Let $p(t):=\frac{\partial L}{\partial \dot{x}}\big(x(t),\dot{x}(t),u(t)\big)$. Then $\big(x(t),p(t),u(t)\big)$ is a solution of equations (\ref{ch}).  Moreover, for each $t_1$, $t_2\in\mathbf{R}$ with $t_1<t_2$, $\bar{x}(t):=x(t+t_1)$ for $t\in[0,t_2-t_1]$, achieves the  minimum in $h_{x(t_1),u(t_1)}(x(t_2),t_2-t_1)$.
\end{proposition}

If a curve $(x(\cdot),u(\cdot)):\mathbf{R}\to M\times\mathbf{R}$ is semi-static, then by Proposition \ref{pr22}, $\big(x(t),p(t),u(t)\big)$ is an orbit of $\Phi^H_t$, where $p(t)=\frac{\partial L}{\partial \dot{x}}\big(x(t),\dot{x}(t),u(t)\big)$. We call it  a semi-static orbit of $\Phi^H_t$.	

\begin{definition}[ Ma\~n\'e set]\label{audeine}
	The Ma\~n\'e set of \eqref{ch} is defined by
	\[
	\tilde{\mathcal{N}}:=\{(x,p,u)\ |\  \big(x(t),p(t),u(t)\big):=\Phi_t^H(x,p,u)\text{ is a semi-static orbit}\}.
	\]
\end{definition}
\begin{definition}
	Let $u_+\in\mathcal{S}^+$ and  $u_-:=\lim_{t\to +\infty} T_t^-u_+$. Define
	\[
	\mathcal{N}_{u_+}:=\{x\in M\ |\  u_-(x)=u_+(x)\}
	\]
	and
	\[
	\tilde{\mathcal{N}}_{u_+}:=\{(x,p,u)\in T^*M\times\R\ |\ x\in\mathcal{N}_{u_+}, \ p=\nabla u_{\pm}(x),\ u=u_{\pm}(x)\}.
	\]
\end{definition}	
Note that $u_{\pm}$ are differentiable at any $x\in\mathcal{N}_{u_+}$. 
From \cite[Lemma 4.7]{WWY2}, we know that $\tilde{\mathcal{N}}_{u_+}$ is well defined and nonempty.

\begin{proposition}(\cite[Corollary 2.4]{RWY})\label{prop:A.6}
	Let $u_\pm\in \mathcal{S}^\pm$. Then 
	$$
	\Phi_{-t}^H \Lambda_{u_-} \subset \Lambda_{u_-}, \quad  \Phi_t^H \Lambda_{u_+} \subset \Lambda_{u_+}, \quad \forall \, t>0,
	$$
	where $\Lambda_{u_\pm}$ is defined in \eqref{0-6}.
\end{proposition} 

\begin{proposition}(\cite[Proposition 2.9]{RWY})\label{lem:RWY+}
	Let $u_+\in \mathcal{S}^+$. Then
	\[
	N_{u_+}=	\tilde{\mathcal{N}}_{u_+}=\tilde{\Sigma}_{u_+}:=\bigcap_{t\geqslant 0}\Phi^H_{t}(\Lambda_{u_+}).
	\]
\end{proposition}
\begin{proposition}(\cite[Lemma 2.5]{RWY})\label{ss}
	Let $u_+\in\mathcal{S}^+$. Then $\tilde{\mathcal{N}}_{u_+}$ is $\Phi_t^H$-invariant. For any $(x_0,p_0,u_0)\in \tilde{\mathcal{N}}_{u_+}$, let $\big(x(t),p(t),u(t)\big):=\Phi_t^H(x_0,p_0,u_0)$. Then $\big(x(t),u(t)\big)$ is a semi-static curve and $\tilde{\mathcal{N}}_{u_+}\subset \tilde{\mathcal{N}}\neq \emptyset$.
\end{proposition}

\section{Proof of Theorem \ref{thm:1}}
In this section we give the proof of Theorem \ref{thm:1}. Let $u_+\in \mathcal{S}^+$. 
\subsection{The representation formula for  solutions}
	\begin{proposition}\label{prop:key-prop}
		Assume (H1)-(H3). For any $S \subset N_{u_+}$, the function 
		$$
		u(x,t):=\lim_{\tau \to +\infty} \inf_{y\in \pi_x \Phi^H_{-\tau} S} h_{y,u_+(y)}(x,\tau+t)
		$$
		is well defined and it is a viscosity  solution of \eqref{eq:HJe}    on $  M \times \R$,  where $N_{u_+}$ is defined in \eqref{0-7}.  Moreover, 
		 \begin{itemize}
		 	\item[(1)]  If $S$ satisfies $S=\Phi^H_\mathcal{T}S$ for some $\mathcal{T}>0$, then $u(x,t)$ is $\mathcal{T}$-periodic in $t$.
		 	\item[(2)]  Define
\begin{equation}\label{eq:def-varphi-S}
	 \varphi_S(x):= \lim_{\tau \to +\infty} \inf_{y\in \pi_x \Phi^H_{-\tau} S} h_{y,u_+(y)}(x,\tau).
\end{equation}
 Then $T_t^- \varphi_S (x)= \varphi_{\Phi_t^H S}(x)$ for any $t>0$.
 \item[(3)]  There exists a constant $c_0>0$ independent of the $S$  such that $\varphi_S(x)$ is $c_0$-Lipschtiz continuous on $M$.
		 \end{itemize}
		
	\end{proposition}
	
	\begin{proof} We divide the proof  into four steps.

\medskip
 
\noindent\textbf{Step 1:} Define 
$$
U_\tau(x,t):=\inf_{y\in \pi_x \Phi_{-\tau}^H S}h_{y,u_+(y)}(x,\tau +t), \quad  \forall  x\in M,\, t\in\R,\,  \tau \in (-t,+\infty).
$$
We will first show that  for each fixed $(x,t)\in M\times \R$, the map $\tau\mapsto U_\tau (x,t)$ is decreasing on $(-t,+\infty)$.
 For any given 
 $$
 X_0:=(x_0,\nabla u_+(x_0),u_+(x_0))\in S,
 $$
by Proposition \ref{lem:RWY+} and Proposition \ref{ss},   $X(t)=(x(t),p(t),u(t)):=\Phi^H_t (X_0) \in N_{u_+} $ for any  $t\in \R $. Note that  $(x(t),u(t))$ is a globally minimizing curve. For each $t_1<t_2\in\R$, there holds 
$$
u_+(x(t_2))=u(t_2)=h_{x(t_1),u(t_1)}(x(t_2),t_2-t_1)= h_{x(t_1),u_+(x(t_1))}(x(t_2),t_2-t_1).
$$  
And thus, we get that for any  $\tau_2>\tau_1$,
\begin{equation}\label{eq:pf-step2-0}
	u_+(x(-\tau_1)) =  h_{x(-\tau_2),u_+(x(-\tau_2))}(x(-\tau_1),\tau_2-\tau_1).
\end{equation}
Note that for any $(x,t)\in M \times \R$,  $\tau_2>\tau_1>-t $, by Proposition  \ref{pr-af} (2) and \eqref{eq:pf-step2-0}, one gets that 
\begin{align*}
	h_{x(-\tau_2),u_+(x(-\tau_2))}(x,\tau_2+t) =&\, \inf_{z\in M} h_{z,h_{x(-\tau_2),u_+(x(-\tau_2))}(z,\tau_2-\tau_1)}(x,\tau_1 +t ) \\
	 \leqslant &\,  h_{ x(-\tau_1),h_{x(-\tau_2),u_+(x(-\tau_2))}(x(-\tau_1),\tau_2-\tau_1)}(x,\tau_1 +t ) \\ =&\, h_{x(-\tau_1),u_+(x(-\tau_1)) }(x,\tau_1 +t).
\end{align*}
 By Proposition \ref{lem:RWY+} and Proposition \ref{ss},  $N_{u_+}$ is $\Phi^H_t$-invariant, together with $S\subset N_{u_+}$, we have  
$$
(x(-\tau), \nabla u_+(x(-\tau)),u_+(x(-\tau))) \in   \Phi_{-\tau}^H S,\quad \forall \tau\in\R.
$$
Therefore, for any $x\in M$,  any $t\in \R$ and $\tau_2>\tau_1>-t$, one can deduce that
	\begin{equation}\label{eq:pf-step2-1}
	\begin{split}
			U_{\tau_2}(x,t)=&\, \inf_{y\in \pi_x \Phi_{-\tau_2}^H S}h_{y,u_+(y)}(x,\tau_2 +t) \\
			 \leqslant   &\,\inf_{y\in  \pi_x\Phi^H_{-\tau_1}S}  h_{y,u_+(y)}(x,\tau_1 +t)=U_{\tau_1}(x,t),
	\end{split}	
	\end{equation}
showing that  $U_\tau(x,t)$ is decreasing  with respect to $\tau$   on $(-t,+\infty)$.

 \medskip
 	\noindent {\bf Step 2:} Next we  show that  there exists a constant $K_1>0$ such that 
 	\begin{align}\label{0-8}
 	| U_\tau(x,t)| \leqslant K_1, \quad \forall x\in M,\, \forall t\in \R \ \text{and} \    \tau\in (-t+1,+\infty).
 	\end{align}
 	and  for each fixed $t>0$ and $\tau>-t$, $U_\tau(\cdot ,t)$ is a continuous function on $M$.

Since $u_+$ is a viscosity subsolution, then by Proposition \ref{pr-sg} (4), we have  
	\begin{equation}\label{eq:pf-thm1-step2-2}
	 u_+(x)\leqslant T_t^- u_+(x)=\inf_{y\in M} h_{y,u_+(y)}(x,t) , \quad \forall x\in  M,\,t>0.
	\end{equation}
	Thus for any  $(x,t)\in M\times \R$, we get that for any $\tau\in (-t,+\infty)$,
	\begin{align*}
		U_\tau(x,t)= \inf_{y\in \pi_x \Phi_{-\tau}^H S}h_{y,u_+(y)}(x,\tau +t) \geqslant \inf_{y\in M}h_{y,u_+(y)}(x,\tau +t ) \geqslant u_+(x)  .
	\end{align*}
	In view of \eqref{eq:pf-step2-1}, for $\tau >-t+1 $,   we have that
	\begin{align*}
			U_\tau(x,t)\leqslant &\, 	  U_{-t+1 }(x,t) =  \inf_{y\in \pi_x \Phi_{ t-1}^H S}h_{y,u_+(y)}(x,1)  \leqslant \max_{ x, y\in M} h_{y,u_+(y)}(x,1):= C_1
	\end{align*}
	Since $h_{.,.}(.,1)$ is uniformly bounded on $M\times [-\|u_+\|_\infty,\|u_+\|_\infty]\times M$, then we complete the proof of \eqref{0-8}  by taking $K_1:=\max\{C_1,\|u_+\|_\infty \}$ which is independent of $S$. 
	
	  By Proposition \ref{pr-af} (1), we have that for any fixed $t>0$ and $\tau>-t$,  $h_{\cdot,\cdot}(\cdot,\tau+t)$ is Lipschitz continuous on $M\times [-\|u_+\|_\infty,\|u_+\|_\infty ] \times M$. It follows that 
$$
U_\tau(\cdot ,t):=\inf_{y\in \pi_x \Phi_{-\tau}^H S}h_{y,u_+(y)}(\cdot ,\tau +t)
$$
is   continuous   on $M$.
	\medskip

	\noindent {\bf Step 3:}  We now show that   $u(x,t):=\displaystyle \lim_{\tau\to +\infty } U_\tau(x,t)$ is   a viscosity solution of equation \eqref{eq:HJe}.

	By Step1 and 2, for any $(x,t)\in M\times \R$, the following limit  exists 
	\begin{equation}\label{eq:eq:pf-thm1-step3-def-u}
	u(x,t):=\lim_{\tau \to +\infty } U_\tau(x,t)= \lim_{\tau\to +\infty }\inf_{y\in \pi_x \Phi_{-\tau}^H S}h_{y,u_+(y)}(x,\tau+t).
	\end{equation}
 We claim that for any given $t \in \R$,
\begin{equation}\label{eq:pf-thm1-step3-0}
		 	\lim_{\tau\to +\infty } U_\tau(x,t)= u(x,t), \quad \text{uniformly on } M. 
		 \end{equation}
		 In fact, for any $t_1<t_2$, any $\tau>-t_1$,   by Proposition \ref{pr-sg} (6) and the continuity  of $U_\tau(\cdot,t)$  in Step 2, we have   
		\begin{align*}
			T_{t_2-t_1}^- U_\tau(x,t_1) =&\,  T_{t_2-t_1}^- \inf_{y\in \pi_x \Phi_{-\tau}^H S} h_{y,u_+(y)}(x,\tau+t_1) \\
			=&\,   \inf_{y\in \pi_x \Phi_{-\tau}^H S}  T_{t_2-t_1}^-h_{y,u_+(y)}(x,\tau+t_1)\\
			=&\,  \inf_{y\in \pi_x \Phi_{-\tau}^H S}   h_{y,u_+(y)}(x,\tau+t_2)\\
			=&\, U_\tau(x,t_2).
		\end{align*}
 We need to show the equi-Lipschitz property of $\{U_{\tau}(\cdot,t) \}_{\tau>-t+2}$. 
		  For  any $x$, $y\in M$ and $\tau > -t+2$, by Step 2  we get that   $\| U_\tau (\cdot ,t-1)  \|_\infty \leqslant K_1$ for any $ \tau>-(t-1)+1$ and thus
		 \begin{align*}
   \big|U_\tau(x,t)-U_\tau(y,t)\big|=&\,   | T_{1}^-U_\tau(x,t-1)- T_{1}^-U_\tau(y,t-1)|   \\
      = & \big| \inf_{z \in M} h_{z,U_{\tau} (z,t-1)} (x,1) -  \inf_{z \in M} h_{z,U_{\tau} (z,t-1)} (y,1) \big| \\
     \leqslant &  \sup _{z \in M} \big| h_{z,U_{\tau} (z,t-1)} (x,1) - h_{z,U_{\tau} (z,t-1)} (y,1)\big|.
\end{align*}
In view of Proposition \ref{pr-af} (1),  $h_{.,.}(.,1)$ is Lipschitz continuous on $M \times [-K_1,K_1] \times M$ with the Lipschitz constant $c_0 >0$  which is independent of $S$, and thus we get that
\begin{equation}\label{eq:eq:pf-thm1-step3-1-Lip}
 |U_{\tau}(x,t)-U_{\tau}(y,t)|  \leqslant c_0 \ d'(x,y), \quad \forall \, \tau >-t+2,
\end{equation}
where $d'(\cdot,\cdot)$  denotes the distance function  defined by the Riemannian metric on $M$. 
This implies that  \eqref{eq:pf-thm1-step3-0} holds true.
For any $t_1<t_2$,  by Proposition \ref{pr-sg} (3), we have  
		\begin{align*}
			T_{t_2-t_1}^- u(x,t_1)=&\,  T_{t_2-t_1}^- \Big( \lim_{\tau\to +\infty } U_\tau(x,t_1) \Big) \\
			=&\, \lim_{\tau\to +\infty }  T_{t_2-t_1}^- U_\tau(x,t_1)= \lim_{\tau\to +\infty } U_\tau(x,t_2)= u(x,t_2),
		\end{align*}
implying that $u(x,t)$ is a viscosity solution of \eqref{eq:HJe}   on $M\times \R$.
	
	\medskip
			   		
			\noindent {\bf Step 4:} 
			For item (1) in the proposition,	it is clear that   $\Phi_{\mathcal{T}}^H S =S$ implies  that $u(x,t)=u(x,t+\mathcal{T})$ for any $(x,t)\in M\times \mathbf{R}$. 
		 For item (2), since 
			  $$
			  \displaystyle \varphi_S(x):=\lim_{\tau \to +\infty} \inf_{y\in \pi_x \Phi_{-\tau}^H S} h_{y,u_+(y)}(x,\tau)=u(x,0), 
			  $$ then $\varphi_S(x)$ is well defined. 
For any $t>0$, since $u(x,t)$ is a viscosity solution of \eqref{eq:HJe}, we have
			 $$
			 T_t^- \varphi_S (x)=T_t^-u(x,0)=u(x,t)=\varphi_{\Phi_t^H S}(x).
			 $$
			 For item (3), notice that  for any $x,y\in M$, as $\tau$ tends to $+\infty$ in \eqref{eq:eq:pf-thm1-step3-1-Lip}, we have that
			 \begin{align*} 
			 	|\varphi_S(x)-\varphi_S(y)|=& \,|u(x,0)-u(y,0)| =\lim_{\tau \to +\infty} | 	 U_\tau(x,0)-U_\tau(y,0)|\leqslant c_0 d'(x,y).
			 \end{align*}
The proof is complete.
	\end{proof}

\subsection{Proof of Theorem \ref{thm:1}}
Before giving the proof of Theorem \ref{thm:1}, we need to prove a lemma.
\begin{lemma} \label{lem:lem-2-2}
Let $\varphi(x)$ be a Lipschitz function on $M$ with $\varphi(x)\geqslant u_+(x)$ for all $x\in M$. If $\Lambda_\varphi \bigcap \Lambda_{u_+}\neq \emptyset$, let $X_0=(x_0,p_0,u_0)\in  \Lambda_\varphi \bigcap \Lambda_{u_+}$ and $(x(t),p(t),u(t)):=\Phi^H_t(X_0)$ for  $t>0$. Then
$$
T_t^- \varphi(  x(t))=h_{x_0,u_+(x_0) }(x(t),t)=u_+(x(t)), \quad \forall t>0.
$$
Moreover,
$$
\Phi^H_t \Big( \Lambda_\varphi \bigcap \Lambda_{u_+} \Big)\subseteq \Lambda_{T_t^- \varphi} \bigcap \Lambda_{u_+}, \quad \forall t\geqslant 0. 
$$
Here, $\Lambda_{\varphi}$ stands for the 1-graph of $\varphi$.
\end{lemma}
\begin{proof}
	By Proposition \ref{pr-sg} (1), we get that  
	\begin{equation}\label{eq:pf-lem-2-1}
	T^-_t \varphi( x) \geqslant T^-_t  u_+(x) \geqslant u_+(x) , \quad \forall x\in M.
	\end{equation}
By Proposition \ref{pr-sg} (4), we have 
	\begin{equation}\label{eq:pf-lem-2-2}
	\begin{split}
		T^-_t \varphi( x(t) )=&\,  \inf_{y\in M} h_{y, \varphi(y) }  \left( x(t),t\right)  \\
		 \leqslant &\, h_{x_0, \varphi(x_0) } \left( x(t),t\right)=   h_{x_0, u_+(x_0) } \left( x(t),t\right).
	\end{split}
		\end{equation}
	 In view of \eqref{eq:pf-lem-2-1} and \eqref{eq:pf-lem-2-2}, one can deduce that
	 \begin{equation}\label{eq:pf-lem-2-3}
	 	 h_{x_0, u_+(x_0) }\left( x(t),t\right) \geqslant T^-_t \varphi( x(t)) \geqslant u_+( x(t) ) , \quad \forall t>0.
	 \end{equation}
	By Proposition  \ref{pr-af} (3), we have
	$$
	h_{x_0, u_+(x_0) }\left(x(t),t\right)= \inf \Big \{u(t) \, | \, (x(s),p(s),u(s))\in S^{x(t),t}_{x_0, u_+(x_0)}\Big \}.
	$$
 Proposition \ref{prop:A.6} shows that
 \begin{equation}\label{eq:pf-Lem2.1-1}
 	  	 \Phi_{-t}^H \Lambda_{u_-} \subset \Lambda_{u_-}, \quad  \Phi_t^H \Lambda_{u_+} \subset \Lambda_{u_+}, \quad \forall \, t>0.
 \end{equation}
 Thus $X_0\in \Lambda_{u_+}$ implies that $ \Phi_t^H(X_0) \in \Lambda_{u_+} $ for any $t>0$. Thus $u(t)=u_+(x(t))$ for any $t>0$. Since 
	$$
	\Big\{ \Phi_s^H(X_0),s\in[0,t ]\Big\} \in  S^{x(t),t}_{x_0, u_+(x_0)}, 
	 $$
 then  
 $$
 h_{x_0, u_+(x_0) }\left( x(t),t\right)\leqslant u_+( x(t) ) , \quad \forall t\geqslant 0.
 $$
In view of  \eqref{eq:pf-lem-2-3} and the above inequality,  
\begin{equation*}\label{eq:pf-lem-2-4}
T_t^- \varphi(x(t))= h_{x_0, \varphi(x_0) }\left(x(t),t\right) =u_+( x(t)), \quad \forall t>0.
\end{equation*}

  By \cite[Theorem 5.3.8]{Cannarsa-book}, $T_t^-\varphi \in\operatorname{SCL}^-(M,\R) $ and $u_+ \in \operatorname{SCL}^+(M,\R)$, where $\mathrm{SCL^-}(M)$ (resp. $\mathrm{SCL^+}(M)$) stands for the set of all functions which are semiconcave (resp. semiconvex) on $M$ with a linear modulus.  Then $-u_+,  T_t^-\varphi-u_+  \in \operatorname{SCL}^-(M,\R)$, and
  $D^+ T_t^-\varphi   (x(t))$, $D^+(-u_+)(x(t))$, $D^+( T_t^-\varphi-u_+ )(x(t))$ are non-empty. Here, $D^+f(x)$ denotes the Fr\'echet superdifferential of $f$ at $x$. 
Since $x(t)$ is a  local minimum point of $T_t^-\varphi-u_+$, then
\[
D^+ T_t^-\varphi(x(t)) + D^+(-u_+)(x(t)) \subset D^+(T_t^-\varphi-u_+)(x(t)) = D(T_t^-\varphi - u_+)(x(t)) = \{0\},
\]
which implies that both $D^+ T_t^-\varphi(x(t))$ and $D^+(-u_+)(x(t))$ are singletons.
Hence both   $T_t^-\varphi$ and $u_+$ are differentiable at $x(t)$ with $p(t)=DT_t^-\varphi(x(t))=Du_+(x(t))$.
This completes the proof.
\end{proof}

\medskip
\begin{proof}[Proof of Theorem \ref{thm:1}]  
 We will show that for any $\mathcal{T}>0$, if there are $u_+\in \mathcal{S}^+$ and a closed subset $S \subset N_{u_+}$ such that conditions (a) and (b) in Theorem \ref{thm:1} hold, then \eqref{eq:HJe} admits uncountably  infinitely  many time-periodic viscosity solutions with fundamental period $\mathcal{T}>0$.

 By Proposition \ref{prop:key-prop} and condition (a), we know that $u(x,t)$ defined in Proposition \ref{prop:key-prop} is a $\mathcal{T}$-periodic viscosity solution of \eqref{eq:HJe}. Notice that
  \begin{align*}
 	u(x,t) :=&\,  \lim_{\tau \to +\infty} \inf_{y\in \pi_x \Phi_{-\tau}^H S} h_{y,u_+(y)}(x,\tau+t)\\
 	=&\,\lim_{n \to +\infty} \inf_{y\in\pi_x \Phi^H_{-n\mathcal{T} } S} h_{y,u_+(y)}(x,n\mathcal{T}+t) \\
 	=&\, \lim_{n \to +\infty} \inf_{y\in \pi_x S} h_{y,u_+(y)}(x,n\mathcal{T}+t).
 \end{align*}

Next, we will show that $u(x,t)$ is a time-periodic viscosity solution with fundamental period $\mathcal{T}$. 
Let $w$ be as in condition (b). From the classical comparison principle for \eqref{eq:HJe}, one can deduce that
$$
T_s^-w(x,0)\geqslant w(x,s), \quad \forall (x,s) \in M\times [0,+\infty).
$$
Note that condition (b) guarantees that $\{x\in M\ |\ w(x,0)=u_+(x)\}=\pi_x S$. Hence for any $y\in\pi_x S$, $w(y,0)=u_+(y)$, and thus
$$
h_{y,u_+(y)}(x,s)=  h_{y, w(y,0)}(x,s) \geqslant T_s^- w(x,0)\geqslant w(x,s).
$$
Consequently, take $s=n\mathcal{T}+t$,
\begin{equation}\label{eq:pf-thm1-2}
	u(x,t):= \lim_{n\to +\infty} \inf_{y\in \pi_x S} h_{y,u_+(y)}(x,n\mathcal{T}+t) \geqslant  \lim_{n\to +\infty}   w(x,t+n \mathcal{T})=  w(x,t).
\end{equation}

Now take any $X:=(x,p,u)\in S$. Since $\Phi^H_{\mathcal{T}}S=S$ by condition (a), we have $$\Phi^H_{-n \mathcal{T}} X:=(x(-n \mathcal{T}),p(-n \mathcal{T} ),u(-n \mathcal{T}))\in S$$ and
$$
u_+(x)\leqslant u(x,0)=  \lim_{n\to +\infty} \inf_{y\in \pi_x S} h_{y,u_+(y)}(x,n\mathcal{T}) \leqslant  \lim_{n\to +\infty} h_{x(-n \mathcal{T} ) ,u_+(x(-n \mathcal{T}))}(x,n\mathcal{T})=u_+(x).
$$
The last equality is due to Lemma \ref{lem:lem-2-2}. Thus $u(x,0)=u_+(x)$ for any $x\in \pi_x S$. 

Note that $u(\cdot,0)=T_t^-u(\cdot,-t)\in \operatorname{SCL}^-(M,\R) $ and $u_+\in \operatorname{SCL}^+(M,\R) $.
Any $x\in \pi_x S$ is a local minimum point of $u(\cdot ,0)-u_+(\cdot)$. Then    $u(\cdot,0)$ and $u_+(\cdot)$ are differentiable at $x$ and $S\subset \Lambda_{u(\cdot,0) } \bigcap \Lambda_{u_+}$. 

Recall that $ \{x\in M\ |\ w(x,0)=u_+(x)\} = \pi_x S$ and $w(x,0)\geqslant u_+(x)$. In view of \eqref{eq:pf-thm1-2},  we have $u_+(\cdot)\leqslant w(\cdot,0)\leqslant u(\cdot,0) $. Thus $\{x\in M\ |\ w(x,0)=u_+(x)\} = \pi_x S$ implies that $\{x\in M\ |\ u(x,0)=u_+(x)\} \subset \pi_x S$. This yields $ \Lambda_{u(\cdot,0) } \bigcap \Lambda_{u_+} \subset S$. Hence
$$
S=  \Lambda_{u(\cdot,0) } \bigcap \Lambda_{u_+}.
$$

Moreover, Lemma \ref{lem:lem-2-2} implies that   
$$
\Phi_t^H S \subset  \Lambda_{T_t^- u(\cdot,0) } \bigcap \Lambda_{u_+} =\Lambda_{u(\cdot,t) } \bigcap \Lambda_{u_+}, \quad \forall t\geqslant0.
$$
  Since  $u(x,t)$ is a  $\mathcal{T}$-periodic viscosity  solution of \eqref{eq:HJe},  we  claim that
\begin{equation}\label{eq:pf-thm1-3}
\Phi_t^H S  = \Lambda_{u(\cdot,t) } \bigcap \Lambda_{u_+}, \quad \forall t\geqslant 0.
\end{equation}
We will prove the claim  by contradiction. Suppose  there exists $t_0>0$ such that 
\begin{equation}\label{eq:pf-thm1-1}
	Y_0\in \Lambda_{u(\cdot,t_0) } \bigcap \Lambda_{u_+}, \quad \text{and} \quad Y_0 \notin \Phi_{t_0}^H S.
\end{equation}
Choose $n_0\in \mathbf{N}$ such that $t_0\leqslant n_0  \mathcal{T}$. Applying Lemma \ref{lem:lem-2-2},  we get that
\begin{align*}
	\Phi^H_{n_0 \mathcal{T}-t_0} Y_0 \in  &\,\Phi^H_{n_0 \mathcal{T}-t_0} \Big( \Lambda_{u(\cdot,t_0) } \bigcap \Lambda_{u_+} \Big) \subset  \Lambda_{T_{n_0 \mathcal{T}-t_0}^- u(\cdot ,t_0)} \bigcap \Lambda_{u_+}\\
	= &\, \Lambda_{  u(\cdot ,n_0 \mathcal{T})} \bigcap \Lambda_{u_+}= \Lambda_{  u(\cdot ,0)} \bigcap \Lambda_{u_+}=S.
\end{align*}
By condition (a), we obtain that  $Y_0  \in \Phi^H_{-n_0 \mathcal{T}+t_0} S= \Phi^H_{t_0} S$ 
which contradicts \eqref{eq:pf-thm1-1}. Hence, we have proved the claim \eqref{eq:pf-thm1-3}.

Note that condition (a) guarantees that $\Phi^H_\mathcal{T} S=S$ and $ \Phi^H_t S \neq S$  for any $t\in  (0,\mathcal{T})$. We next  prove that  
$$
u (x,t) \not\equiv u(x,0), \quad \forall t\in (0,\mathcal{T}).
$$
 Assume by contradiction that there exists $t_1\in  (0,\mathcal{T})$ with $u (x,t_1) \equiv u(x,0)$ on $ M$. Then  \eqref{eq:pf-thm1-3}  shows that 
 $$
 \Phi_{t_1}^H S  = \Lambda_{u(\cdot,t_1) } \bigcap \Lambda_{u_+}=    \Lambda_{u(\cdot,0) } \bigcap \Lambda_{u_+}=S
 $$
 which  contradicts condition (a). Hence $u(x,t)$ is a  $\mathcal{T}$-periodic viscosity solution of equation \eqref{eq:HJe}  with fundamental period $\mathcal{T}$. 

Finally,   assume that (a') holds. Note that
 for any $a \in (0, \mathcal{T}  )$, $u(x,t+a)$ is also a $\mathcal{T}$-periodic viscosity  solution of \eqref{eq:HJe} with fundamental period $\mathcal{T}$. Hence for any   $a \in (0, \frac{ \mathcal{T}}{2})$  
	$$
	\widetilde u_{a}(x,t):=\min \{u(x,t), u(x,t+a) \}
	$$
	is still a $\mathcal{T}$-periodic viscosity solution of \eqref{eq:HJe}.   By \eqref{eq:pf-thm1-3},  we have
\begin{equation}\label{eq:pf-thm1-5}
	\Lambda_{\widetilde{u}_a(\cdot,t)} \cap \Lambda_{u_+} = \Phi_t^H S \cup \Phi_{t+a}^H S.
\end{equation}
 Suppose that $r \in (0,\mathcal{T})$ is a period of $\widetilde{u}_a$. Then  \eqref{eq:pf-thm1-5} yields
\[
\Phi_r^H S \cup \Phi_{r+a}^H S = S \cup \Phi_a^H S.
\]
By condition $(a')$, we have  $r = a$ and $ r+a \equiv 0 \pmod{\mathcal{T}}.$ This implies $2a = \mathcal{T}$, which is impossible since $0<a<\mathcal{T}/2$. Thus $\mathcal{T}$ is the fundamental period  of  $\widetilde{u}_a(x,\cdot)$. Furthermore, if
\[
\widetilde{u}_a(x,t) = \widetilde{u}_b(x,t+c)
\]
for some $a,b\in(0,\mathcal{T}/2)$ and $c\in \R$, then \eqref{eq:pf-thm1-5} implies
\[
S \cup \Phi_a^H S = \Phi_c^H S \cup \Phi_{c+b}^H S.
\]
Condition ($a'$) implies that either $a=b$, or $a+b=\mathcal{T}$. Since $a,b<\mathcal{T}/2$, the latter is impossible. Hence $a=b$. Therefore, equation \eqref{eq:HJe} has uncountably infinitely many  $\mathcal{T}$-periodic viscosity solutions
$\{\widetilde{u}_a | 0<a<\mathcal{T}/2\}$ with fundamental period $\mathcal{T}$. 
 \end{proof}

\section{Proof of Theorem \ref{thm:2-}}
 Throughout this paper, we identify the unit circle $\T$ with $[0,2\pi]$, where 0 and $2\pi$ are identified. 
\subsection{Some basic analysis of equation \eqref{0-3}}
In this section we will show when $\lambda<\lambda_1$ the unique forward weak KAM solution $u_+$ of \eqref{0-3} 
is of class $C^{1,1}$ and thus it is a classical solution of the above equation.

Recall that $V:\T\to\R$ is a smooth Morse function. Then $V$ has an even number of critical points, all of which are nondegenerate. Furthermore, the local maxima and local minima alternate around the circle. Denote these critical points by, in order:  $x_1$, $\cdots$, $x_n$, where $n$ is even. Without loss of generality, we assume that $x_i$ is a local maximum point for every odd $i$. More precisely,
\begin{itemize}
	\item $V'(x_1)=V'(x_2)=\cdots =V'(x_n)=0$,
	\item $V''(x_1)<0$, $V''(x_2)>0$, $V''(x_3)<0$, $\cdots$, $V''(x_n)>0$.
	\item $V'(x)<0$ for $x\in (x_1,x_2)$;\quad $V'(x)>0$ for $x\in (x_2,x_3)$, $\cdots$.
	\item $V(x_1)>V(x_2)$, $V(x_2)<V(x_3)$, $V(x_3)>V(x_4)$, $\cdots.$
\end{itemize}

The contact Hamiltonian system associated with \eqref{DHJ} reads
\begin{equation}\label{eq:ode-I}
\begin{cases}
		\dot x=p, \\
		\dot p=-V'(x)- \lambda p,\\
		\dot u=\frac{1}{2}p^2 -V(x)- \lambda u.
	\end{cases}
\end{equation}
It is clear that \eqref{eq:ode-I} is a specific  case of \eqref{ch}. We still use $\Phi_t^H$ to denote the local flow of \eqref{eq:ode-I}. System \eqref{eq:ode-I} has exactly $n$ equilibria:
$$
P_i=(x_i,0,\frac{ -V(x_i)}{\lambda}),\quad i=1,\cdots,n.
$$ 

\begin{lemma}\label{lem1}
	Assume 
	$$
	\lambda <\lambda_1.
	$$
	Then   
	$$
	\psi_1(x):= - \frac{V(x)}{\lambda} , \quad x\in \mathbf{T}
	$$
	is a viscosity supersolution of equation \eqref{0-3}. Let
	$$
	\widetilde \varphi_i(x): =   
	-\frac{\lambda }{4  }(x-x_i)^2 -\frac{V(x_i) }{\lambda} , \quad x\in \mathbb{\R}, \quad i=1,2.
	$$
	Then
	$$
	\varphi_i(x):=\min_{k\in \mathbf{Z}}\widetilde \varphi_i(x+2k\pi) =\min_{k\in \mathbf{Z}} \Big\{ -\frac{\lambda }{4  }(x-x_i+2k\pi )^2 -\frac{V(x_i)}{\lambda} \Big\},\quad x\in \T,\quad i=1,2,
	$$
	are two viscosity subsolution of  \eqref{0-3} satisfying $P_1\in \Lambda_{\varphi_1},P_2\in \Lambda_{\varphi_2}$ and $\{P_1,P_2\}  \subset \Lambda_{\psi_1}$.  
\end{lemma}
\begin{proof}
	By direct computation we get that for any $x\in \mathbf{T}$,
	\begin{align*}
		&\, \frac{1}{2} (  \psi_1'(x) )^2 +V(x) +\lambda \psi_1 (x)= \frac{1}{2} (  \psi_1'(x) ) ^2\geqslant 0.
	\end{align*}
This implies that $\psi_1$ is a classical supersolution and thus is also a viscosity supersolution of \eqref{0-3}.

	Since $\lambda<\lambda_1<0$, then for any  $x\in \mathbf{R}$, we have 
	\begin{align*}
		\frac{1}{2} ( \widetilde \varphi_i'(x) )^2 +V(x)+ \lambda \widetilde \varphi_i (x)
		=&\, \frac{1}{2} ( \widetilde \varphi_i'(x) )^2   +V(x)-V(x_i)- \frac{\lambda^2 }{4  } (x-x_i)^2 \\
		= &\,- \frac{\lambda^2}{8   }  (x-x_i)^2+V(x)-V(x_i)\\
		\leqslant &\, - \frac{\lambda^2}{8   }  (x-x_i)^2+ \frac{1}{2} \max_{x\in \T} V''(x)\cdot(x-x_i)^2 \\
		\leqslant  &\,  0,  \quad i=1,2.
	\end{align*}
Notice that
		\begin{align*}
			\varphi_i(x):=&\, \min_{k\in \mathbf{Z}}\widetilde \varphi_i(x+2k\pi) =\begin{cases}
				\min \Big\{ \widetilde \varphi_i(x-2\pi),\widetilde \varphi_i(x)\Big\} , \quad x_i\in [0,\pi],\medskip \\
				\min \Big\{ \widetilde \varphi_i(x),\widetilde \varphi_i(x+2\pi) \Big\},\quad x_i\in (\pi,2\pi),
			\end{cases} 
		\end{align*}
		and
		\begin{align*}
		\text{if}\ \	x_i\in [0,\pi],\quad\quad	\text{then}\ \ \min \Big\{ \widetilde \varphi_i(x-2\pi),\widetilde \varphi_i(x)\Big\} =\begin{cases}
				\widetilde \varphi_i(x), \quad &0\leqslant x\leqslant x_i+\pi,\\
				\widetilde \varphi_i(x-2\pi), \quad &x_i+\pi \leqslant x\leqslant 2\pi,
			\end{cases}\\
		\text{if}\ \	x_i\in (\pi,2\pi) ,\quad\quad \text{then}\ \ \min \Big\{\widetilde \varphi_i(x), \widetilde \varphi_i(x+2\pi)\Big\} =\begin{cases}
				\widetilde \varphi_i(x+2\pi), \quad &0\leqslant x\leqslant x_i-\pi,\\
				\widetilde \varphi_i(x), \quad &x_i-\pi \leqslant x\leqslant 2\pi.
			\end{cases}
		\end{align*}
		Thus,  for any given  $i\in\{1,2\}$, $\varphi_i$ possesses exactly one point of non-differentiability. For every point of differentiability of $\varphi_i$, we have
	\begin{align*}
		&\, \frac{1}{2} (   \varphi_i'(x) )^2 +V(x)+ \lambda  \varphi_i (x) 
		\leqslant  0.
	\end{align*}
So, $\varphi_i$ is   a  Lipschitz and almost everywhere subsolution of \eqref{0-3}. Since $H(x,p,u)=\frac12p^2+V(x)+\lambda u$ is convex in $p$, then $\varphi_i$ is also a viscosity  subsolution.
	
By definition, it is clear that $P_1\in \Lambda_{\varphi_1},P_2\in \Lambda_{\varphi_2}$ and $\{P_1, P_2\} \subset \Lambda_{\psi_1}$.
The proof is now complete.
\end{proof}

\begin{lemma}\label{lem2}
	Assume  $\lambda<\lambda_1 $. Then  $u_+$ satisfies
	$$
  \psi_1\leqslant u_+ \leqslant 	\min \{ \varphi_1,\varphi_2 \}. 
	$$ 
	Moreover, 
	$ \{P_1,P_2\} \subset \Lambda_{u_+}$,   $u_+$ is differentiable at $x_1$ and $x_2$  with  $u_+'(x_1)=u_+'(x_2)=0$.
\end{lemma}
\begin{proof}
	Since $u_+$ is a forward weak KAM solution,
	then it is semi-convex. Moreover, $u_+$ is  an almost everywhere supersolution and a viscosity subsolution of \eqref{0-3}. From  Lemma \ref{lem1} we know that $\psi_1$ is a classical supersolution of \eqref{0-3} and $\varphi_1$, $\varphi_2$ are viscosity  subsolutions \eqref{0-3}. In view of Proposition \ref{prop:comparison-decreasing}, we have 
	$$
	 \psi_1\leqslant u_+, \quad u_+ \leqslant   \varphi_1, \quad u_+ \leqslant \varphi_2, 
	$$ 
	which implies that
	$$
	  \psi_1\leqslant u_+ \leqslant 	\min \{ \varphi_1,\varphi_2 \}.
	$$
	Thus, $u_+$ is differentiable at $x_1,x_2$  with  $u_+'(x_1)=u_+'(x_2)=0$ and $\{P_1,P_2\} \subset \Lambda_{u_+}$.
\end{proof}

A direct consequence is stated as follows.
\begin{corollary}\label{lem-cor-1}
Assume $\lambda<\lambda_1$.  	$u_+$ is differentiable at $x_i$,  and 
	$$
	P_i:=  \Big(x_i,0,\frac{ -V(x_i)}{\lambda}\Big) \in\Lambda_{u_+},\quad i=1,2,\cdots, n.
	$$
\end{corollary}

Notice that $u_+$ is a fixed point of forward solution semigroup, i.e.,
\[
T^{+}_t u_+=u_+,\quad\forall t\geqslant0.
\]
By  Proposition \ref{IVP} or \cite[Sect. 2.2.3]{WWY2}, the above equality implies that for any $x\in\mathbf{R}$, there is an orbit
\begin{align}\label{7-3}
(x(t),p(t),u(t)),\quad t\in [0,+\infty)
\end{align}
of \eqref{eq:ode-I} such that 
$$
x(0)=x,\,p(0)\in D^\ast u_+(x),\,u(t)=u_+(x(t)),
$$
where $D^{\ast}u_+(x)$ denotes the set of all  reachable gradients of $u_+$ at $x$. Moreover, 
\begin{equation}\label{eq:7-4}
x(t)\in\mathcal{D}(u_+) \quad \text{and} \quad u'_+(x(t))=p(t), \quad  \forall t>0,
\end{equation}
and $\omega (x(0),p(0),u(0))$ is a nonempty, connected, $\Phi_t^H$-invariant set which is contained in the non-wandering set of $\Phi_t^H|_{M^0}$, where
$$
M^0:=\{(x,p,u)\in T^*\T \times \R\ |\  H(x,p,u)=0\}.
$$
It is clear that $M^0$ is $\Phi_t^H$-invariant since 
\begin{equation}\label{eq:pf-lem3.3+++1}
	\frac{d}{dt}H(\Phi_t^H z)= -\lambda \cdot H( \Phi_t^H z), \quad \forall z\in T^*\T\times \R,\, t\in \R.
\end{equation}
Note that $x(t)$ in \eqref{7-3} satisfies that
\[
u_+(x(t))-u_+(x(s))=\int^{t}_{s} L(x(\tau), \dot x(\tau),u_+(x(\tau)))\ d\tau,  \quad \forall 0 \leqslant s\leqslant t.
\]
So, $(x(t),p(t),u(t))$ is called a $(u_+,L,0)$ -calibrated orbit.

\subsection{Dynamics of contact Hamiltonian system \eqref{eq:ode-I}}
In this part, we always assume \(\lambda<\lambda_1\). Use $\Sigma(z_0,z_1) $ to denote the set of all $z\in T^* \mathbf{T} \times \R $ satisfying 
$\displaystyle \lim_{t \to -\infty} \Phi^H_t(z)=z_0,  \lim_{t \to +\infty} \Phi^H_t(z)=z_1$, i.e.
$$
\Sigma(P_i,P_j):=\Big\{z\notin \{P_1,\cdots ,P_n\}\, | \, \alpha(z)=\{P_i\}, \omega(z)= \{P_j\} \Big\}.
$$
The proposition below analyzes the structure of the set $\Sigma(P_i,P_j)$.
\begin{proposition}\label{prop:prop-3.2}
 For any given $i$, $j\in\{1,\cdots,n\}$,  $\Sigma(P_i,P_j) \neq \emptyset $
	if and only if  $j$ is odd and $i=j\pm 1$ (mod $n$), i.e.,
	$$
	\Sigma(P_i,P_j)  \in 
	 \Big\{ \Sigma(P_2,P_1) , \Sigma(P_2,P_3), \cdots,  \Sigma(P_n,P_{n-1}),\Sigma(P_n,P_1) \Big\}.
	 $$	 
	In this case,  
	 \begin{itemize}
	 \item If $n\geqslant 4$, for any $z_0\in \Sigma(P_i,P_j)$, there holds $\Sigma(P_i,P_j) =\{ \Phi_t^H z_0, t\in \R \} $.
    \item  If $n=2$, there are $z_0 , z_1 \in \Sigma(P_i,P_j)$ satisfying $\pi_xz_0 \in  (x_1,x_2), \pi_xz_1 \in  (x_2,x_1) $, there holds  
	 $$
 \Sigma(P_i,P_j) =\{ \Phi_t^H z_0, t\in \R\}  \cup \{ \Phi_t^H z_1,t\in \R \}. 
    $$
	\end{itemize}
\end{proposition}


In order to prove the above proposition, we need to show two lemmas first.
\begin{lemma}\label{lem3.3++}
 The non-wandering set of $\Phi_t^H\big|_{M^0}$ consists of fixed points $\{P_1 , P_2, \cdots , P_n\}$. 
If  $\Sigma(P_i,P_j) \neq \emptyset$ for some $i,j \in \{1,2,\cdots, n\}$, then
$$
 j \text{ is odd \quad and } \quad \Sigma(P_i,P_j)\subset \big(M^0 \cap W^s(P_j)\big),
 $$
where $W^s(P_j)$ denotes the one-dimensional stable manifold of $P_j$.
\end{lemma}
\begin{proof}
	  Firstly,  we show that $\Sigma(P_i,P_j)\subset M^0$.
  By the definition of $P_i$, $\{P_1 , P_2, \cdots , P_n\}\subset M^0$. Note that for any $z\in \Sigma(P_i,P_j)$,  $\alpha(z)=\{P_i\}\in M^0$ and $\omega(z)=\{P_j\}\in  M^0$. Combining with \eqref{eq:pf-lem3.3+++1},	we obtain that $\Phi_t^H z \subset M^0 $ for any $ t\in \R$. This yields that $\Sigma(P_i,P_j)\subset M^0$.

	Secondly,  we claim that   the non-wandering set of $\Phi_t^H|_{M^0}$ consists of fixed points $\{P_1 , P_2, \cdots , P_n\}$.  Assume there is an orbit $(x(t),p(t),u(t))$, $t\in\R$  of \eqref{eq:ode-I} belongs to the non-wandering set. Since $\dot u(t)=p^2(t)\geqslant 0$,  there is $u_0\in \R$ such that $u(t)\equiv u_0$ and $\dot{u}(t)=|p(t)|^2\equiv0$. Thus $\dot x(t)= p(t)\equiv 0$ implies that there is  $x_0\in \T$ satisfying 
	$$
	x(t)\equiv x_0, \quad \text{and} \quad \dot p(t)=-V'(x_0)-\lambda p(t)=0.
	$$
	 This shows that the non-wandering set of $\Phi_t^H\big|_{M^0}$ consists of fixed points $\{P_i , P_2, \cdots , P_n\}$.
 
 Next,  we linearize the first two equations of \eqref{eq:ode-I} on $M^0$.  When $i$ is odd,  $V''(x_i)<0 $ and $P_i$ is a fixed point of $\Phi_t^H\big|_{M^0}$ with two eigenvalues 
 	$$
 	\frac{-\lambda-\sqrt{ \lambda^2-4 V''(x_i)}}{2}<0, \quad \frac{-\lambda+\sqrt{ \lambda^2-4 V''(x_i)}}{2}>0.
 	$$
 	When $i$ is even,  $V''(x_i)>0 $ and $P_i$ is a fixed point of $\Phi_t^H\big|_{M^0}$ with two  eigenvalues  	
 	 	\begin{align*}
 	 		 	\frac{-\lambda+\sqrt{ \lambda^2-4 V''(x_i)}}{2}\geqslant \frac{-\lambda-\sqrt{ \lambda^2-4 V''(x_i)}}{2}>0, \quad \quad  &\lambda \leqslant -2\sqrt{V''(x_i)}, \\	
\frac{-\lambda+ \sqrt{4 V''(x_i) -\lambda^2} \cdot i }{2}, \quad \frac{-\lambda- \sqrt{4V''(x_i) -\lambda^2} \cdot i }{2}, \quad \quad
 & \lambda \in ( -2\sqrt{V''(x_i)}, 0).
 	 	\end{align*}
Here, $i$ in the above line denotes the imaginary unit, unlike the subscript in $x_i$. 
Therefore, we have
 	\begin{itemize}
 		\item  when  $i$ is odd,  $P_i$  are  saddles of $\Phi_t^H$ with  one-dimensional stable manifold  $W^s(P_i)$,
 		\item when $i$ is even, $P_i$  are fixed points (nodal source or unstable focus) of $\Phi_t^H$.
 	\end{itemize}
Since $\Sigma(P_i,P_j) \neq \emptyset$, for any $z\in \Sigma(P_i,P_j) $,   $\omega(z)=\{P_j\}\in M^0$  implies that $z$ lies on the stable manifolds of $P_j$, which shows that $j$ is odd. Here $\omega(z)$ stands for the $\omega$-limit set of $z$.
\end{proof}

\begin{lemma}\label{lem3.4++}
	For any $ x\in (x_{i},x_{i+1})\cap \mathcal{D} (u_{+})$,  
\begin{equation}\label{eq:pf-Lem3.3-claim}
 	X= (x,u_+'(x), u_+(x)) \in\begin{cases}
 	 	 \Sigma(P_i,P_{i+1}), \quad i \text{ is even,} \\
 	 	  \Sigma(P_{i+1},P_i), \quad i \text{ is odd.}
 	 \end{cases}
\end{equation}
\end{lemma}
\begin{proof}
	 Notice that the $\omega$-limit set of each $(u_+,L,0)$-calibrated orbit is a connected and contained in the non-wandering set of $\Phi^t_{H}\big|_{M^0}$. By Lemma \ref{lem3.3++}, it has to be one of the  fixed points $P_i$ with odd $i$. Hence, every calibrated orbit lies on the stable manifolds of one of the fixed points $P_i$ with odd $i$. For any $ x\in (x_{i},x_{i+1})\cap \mathcal{D} (u_{+})$, let $X:= (x,u_+'(x), u_+(x))\in \Lambda_{u_+}$. Then
\begin{equation}\label{eq:pf-Lem3.3-3.2}
 \omega (x,u_+'(x), u_+(x)) = \{P_i \} \quad   \text{for some odd } i,
\end{equation}
where $\omega (x,u_+'(x), u_+(x))$ denotes the $\omega$-limit set of  $(x,u_+'(x), u_+(x))$. 
	 We focus on the proof of \eqref{eq:pf-Lem3.3-claim} with odd $i$.  The proof of the other case when $i$ is even is quite similar. 
	 
	  First, we show that   $\displaystyle \lim_{t\to +\infty}\Phi^H_t (X)=P_i$. Assume by contradiction  that $\omega(X)= P_j$ with $j\neq i$.  Due to \eqref{eq:pf-Lem3.3-3.2}, $j$ is odd and $X\in W^s(P_j)$. Then, by  $ x\in (x_{i},x_{i+1})\cap \mathcal{D}(u_{+})$,
 	  there exists $t_0>0$ such that 
 	\begin{equation}\label{eq:pf-Lem3.3-3.3}
 		 \pi_x (\Phi_{t_0}^H X)=x_i\, \text{ or }\, x_{i+1}.
 	\end{equation}
By Proposition \ref{prop:A.6},  $\Phi_t^H \Lambda_{u_+} \subset   \Lambda_{u_+}$ for any $t\geqslant 0$, and thus we have 
 	\begin{equation}\label{eq:pf-Lem3.3-3.3-1}
 	\Phi_{t_0}^H X\in \mathrm{W}^{s}(P_j), \quad 
 	\text{and} \quad  \Phi_{t_0}^H X\in \Lambda_{u_+}.
 	\end{equation} 
 	By the definition of $W^s(P_j)$, one can deduce that $W^s(P_j) \cap \{ P_i,P_{i+1} \}=\emptyset$. Thus, $\Phi_{t_0}^H X, P_{i},P_{i+1}$ are different points. In view of Corollary \ref{lem-cor-1} and  \eqref{eq:pf-Lem3.3-3.3-1} ,  $\Phi_{t_0}^H X, P_{i},P_{i+1} \in \Lambda_{u_+}$.
 	 In view of  \eqref{eq:pf-Lem3.3-3.3}   and differentiability of $u_+$ at  $x_i,x_{i+1}$, we get that 
 	  $$
 	   \Phi_{t_0}^H X=P_i=\{ (x_i,u_+'(x_i),u_+(x_i)) \}  \quad \text{or} \quad   \Phi_{t_0}^H X=P_{i+1}=\{ (x_{i+1},u_+'(x_{i+1}),u_+(x_{i+1}))\},
 	   $$ 	   
 	  a   contradiction.
 	   
 	   \medskip
 	   
 	    	 Next,  we show that   $\displaystyle \lim_{t \to -\infty} \Phi_t^H X = P_{i+1}$. 
 	 Note that Corollary \ref{lem-cor-1} implies that  $ \{  P_1, P_2, \cdots P_n \} \subset \Lambda_{u_+}$. Notice that $P_{i+1}$  is a fixed point of $\Phi_t^H$  on $M^0$. Take a point $X_0:=(x_0,u_+'(x_0),u_+(x_0) )\in \Lambda_{u_+} \subset M^0 $   satisfying 
 	 $$
 	 x_0\in (x_{i+1}-\epsilon ,x_{i+1})\cap \mathcal{D}u_+, \quad |x_0-x_{i+1} |<\epsilon,
 	 $$
 	  where $\epsilon>0$ is small enough. Since $u_+$ is Lipschitz continuous and $X_0, P_{i+1}\in M^0$,  $u_+'(x_{i+1})=0$, then
 	 $$
 	 \frac{1}{2}(u_+'(x_0))^2+V(x_0)+\lambda u_+(x_0)=  \frac{1}{2}(u_+'(x_{i+1}))^2+V(x_{i+1})+\lambda u_+(x_{i+1})=V(x_{i+1})+\lambda u_+(x_{i+1})
 	 $$
 	 implies that 
 	 $$
 	 \frac{1}{2} |u_+'(x_0)|^2\leqslant \epsilon \Big( \max_{x\in \T} V'(x) +|\lambda|  \cdot \text{Lip}(u_+) \Big),
   	 $$
   	 where \text{Lip}$(u_+)$ is the Lipschitz constant of $u_+$. 
 	  Thus there exists a constant $C_1>0$ such that the distance between $X_0$ and $P_{i+1}$ is bounded by  $C_1\cdot \sqrt{\epsilon}  $.
  Since $M^0$ is $\Phi^H_t$-invariant,  we have $ \Phi_{-t}^H X_0 \in M^0 $ for any $  t>0 $.   Since $P_{i+1}$ is   a source or unstable focus on $M^0$, then we have
 	 $$
 \lim_{t\to -\infty} \Phi_{t}^H X_0 = P_{i+1}.
 	 $$ 
 In view of $\lim_{t\to +\infty} \Phi_t^H(X_0) = P_i$, we deduce  that $X_0\in \Sigma(P_{i+1},P_i)$. 
 	
 	For any $X\in \Lambda_{u_+}$ with $x\in (x_{i},x_{i+1})\cap \mathcal{D} (u_{+})$, due to  $X_0\in \Sigma(P_{i+1},P_i)$,  
 	then  there exists $t_1>0$ such that $\pi_x ( \Phi^H_{t_1}X_0 )= \pi_x X$. Notice that $X\in \Lambda_{u_+}$ and $\Phi^H_{t_1}X_0 \in  \Phi^H_{t_1}\Lambda_{u_+} \subset \Lambda_{u_+}$. Thus we obtain that  
   $\Phi^H_{t_1}X_0=X$. Hence  $ X\in \Sigma  (P_{i+1},P_i)$. 
 	The proof is complete. 
\end{proof}
 
\begin{proof}[Proof  of Proposition \ref{prop:prop-3.2}]
Firstly, as a direct  consequence of Lemma \ref{lem3.4++},  we know  that each element of set $$
	 \Big\{ \Sigma(P_2,P_1) , \Sigma(P_2,P_3), \cdots,  \Sigma(P_n,P_{n-1}),\Sigma(P_n,P_1) \Big\}$$ is not-empty. Next, suppose that there exists a point $ z_0\in \Sigma (P_i,P_j)\neq \emptyset$. By Lemma \ref{lem3.3++}, $j$ is odd and $z_0\in W^s(P_j)$. Notice that for any $z_1,z_2\in \Lambda_{u_+} $ with $\pi_x(z_1)\in (x_{j-1},x_j)$,  $\pi_x(z_2)\in (x_{j},x_{j+1})$ there hold
	 $$
	 z_1\in \Sigma (P_{j-1},P_j), \quad 	 z_2\in \Sigma (P_{j+1},P_{j}).
	 $$
	 Applying Lemma \ref{lem3.3++} again, we get that
	 \begin{equation}\label{eq:orbit-z1z2}
	 \{ \Phi_t^H z_1\ |\ t\in \R \} \subset \Sigma (P_{j-1},P_j) \subset W^s(P_{j}) , \quad  \{ \Phi_t^H z_2\ |\ t\in \R \} \subset  \Sigma (P_{j+1},P_{j})\subset W^s(P_{j}). 
	 \end{equation}
	 Notice that the stable manifold of $P_j$ is one-dimensional and $ \{ \Phi_t^H z_1, t\in \R \} \cap \{ \Phi_t^H z_2, t\in \R \}=\emptyset$. Thus, 
\begin{equation}\label{eq:str-Ws}
	 \{ \Phi_t^H z_1\ |\ t\in \R \} \cup \{ \Phi_t^H z_2\ |\ t\in \R \}\cup \{ P_{j}\} = W^s(P_{j}).
\end{equation}
	 Hence, $z_0\in W^s(P_j)\backslash \{P_j \} $ yields that $z_0\in\{ \Phi_t^H z_1\ |\ t\in \R \} $ or  $z_0\in\{ \Phi_t^H z_2\ |\ t\in \R \} $ and thus $z_0\in \Sigma (P_{j-1},P_j)$ or $z_0\in \Sigma (P_{j+1},P_j)$.  This completes the proof of  $\Sigma(P_i,P_j) \neq \emptyset $
	if and only if
	$$
	\Sigma(P_i,P_j)  \in 
	 \Big\{ \Sigma(P_2,P_1), \Sigma(P_2,P_3), \cdots,  \Sigma(P_n,P_{n-1}),\Sigma(P_n,P_1) \Big\}.
	 $$	 
	 
	 Moreover, if $n\geqslant 4$, for any $z_0\in \Sigma(P_i,P_j)$, then $j$ is odd and $i=j\pm 1$. Notice that $\Sigma(P_i,P_j) \subset W^s(P_j)\backslash \{P_j \}$. Then \eqref{eq:str-Ws} implies that
	 $$
	 \Sigma(P_i,P_j) \subset  \Big(\{ \Phi_t^H z_1, t\in \R \} \cup \{ \Phi_t^H z_2, t\in \R \}\Big).
	 $$ 
Hence, 
\begin{itemize}
	\item If $i=j-1$, by $\Sigma(P_i,P_j) \cap \Sigma(P_{j+1},P_j)=\Sigma(P_{j-1},P_j) \cap \Sigma(P_{j+1},P_j)=\emptyset$ and $\{ \Phi_t^H z_2\ |\ t\in \R \} \subset   \Sigma(P_{j+1},P_j)$ obtained in \eqref{eq:orbit-z1z2}, we have 
	$$
	 \Sigma(P_i,P_j)=  \Sigma(P_{j-1},P_j) \subset  \{ \Phi_t^H z_1\ |\  t\in \R \}\subset   \Sigma(P_{j-1},P_j)
	$$
	and thus $ \Sigma(P_i,P_j)= \{ \Phi_t^H z_1\ |\ t\in \R \} $.
	\item If $i=j+1$, by similar arguments we get that $ \Sigma(P_i,P_j)= \{ \Phi_t^H z_2\ |\ t\in \R \} $.
\end{itemize}

 	If $n=2$, the fact that the subscript $j$ of $P_{j}$ is odd  implies that $j=1$ and $P_{j-1},P_{j+1}$ are the same point $P_2$. From Lemma \ref{lem3.4++}, we get that for
 	any $z_1$, $z_2\in \Lambda_{u_+} $ with $\pi_x(z_1)\in (x_{2},x_1)$, $ \pi_x(z_2)\in (x_{1},x_{2})$,  there hold $z_1$, $z_2\in \Sigma(P_2,P_1)$. Thus \eqref{eq:orbit-z1z2} and  \eqref{eq:str-Ws} imply that
 	$$
 	W^s(P_1) \backslash \{P_1 \} = \{ \Phi_t^H z_1, t\in \R \} \cup \{ \Phi_t^H z_2, t\in \R \} \subset \Sigma(P_2,P_1)\subset  W^s(P_1) \backslash \{P_1 \}.
 	$$
 	Hence, we deduce that $\{ \Phi_t^H z_1, t\in \R \} \cup \{ \Phi_t^H z_2, t\in \R \}=\Sigma(P_2,P_1)$.
\end{proof} 
  
\medskip

\subsection{Dynamical structure of  $\Lambda_{u_+}$}
Just as in the preceding section, we always assume $\lambda <\lambda_1 $.  
Firstly, we prove the following lemma.
               
\begin{lemma}\label{lem:decreasing}
Assume  $x_2\in \mathcal{D}(u_+) $ and $P_2\in  \Lambda_{u_+}$.
 For any $y_0\in \mathcal{D} (u_+)$ satisfying $x_1< y_0<x_2$,  let  $ Y_0:=(y_0,u_+'(y_0),u_+(y_0) )\in \Lambda_{u_+}$. Then  $ \Phi^H_t Y_0 \in \Lambda_{u_+} \cap W^s(P_1)$ for all $t>0$ and
 	 	\begin{equation}\label{eq:0++}
  \pi_x( \Phi^H_t Y_0) \text{ is strictly  decreasing in}\ t>0.
 	\end{equation}
\end{lemma}
\begin{proof}
	 	  In view of  Lemma \ref{lem3.4++} and   \ref{lem3.3++}, we get that  
	 	  $$
	 	   Y_0:=(y_0,u_+'(y_0),u_+(y_0) )\in \Lambda_{u_+} \cap W^s(P_1).
	 	  $$
 	Due to $\Phi_H^t \Lambda_{u_+} \subset \Lambda_{u_+}$ for any $t>0$, we have 
 	$$
 	\Phi^H_t Y_0 \in \Lambda_{u_+} \cap  W^s(P_1), \quad \forall t>0.
 	$$
 One can deduce that $\pi_x( \Phi^H_t Y_0)$ is a strictly monotone function in $t>0$. Otherwise, there would be  $t_1$, $t_2>0$ such that $\pi_x(\Phi^H_{t_1} Y_0)=\pi_x(\Phi^H_{t_2} Y_0)$ with different $t_1$, $t_2$, $\Phi^H_{t_1} Y_0$,$\Phi^H_{t_2} Y_0$  are different points.  This contradicts that $\Phi^H_{t_2} Y_0$, $\Phi^H_{t_1} Y_0\in \Lambda_{u_+}$   and the differentiability of $u_+$ at $\pi_x(\Phi^H_{t_1} Y_0)=\pi_x(\Phi^H_{t_2} Y_0)$  in \eqref{eq:7-4}.
 	 
 	 	If  $ \pi_x( \Phi^H_t Y_0)$ is strictly increasing in $t>0$,  owing to $\displaystyle \lim_{t\to +\infty}  \Phi^H_t Y_0=P_1 $,  there exists $t_0>0$ such that $\pi_x ( \Phi^H_{t_0} Y_0)= x_2$. This  contradicts that $\Phi^H_{t_0} Y_0$,  $P_2\in\Lambda_{u_+}$,   differentiability of $u_+$ at $x_2$ and $ \Phi^H_{t_0} Y_0 \in W^s(P_1)$, $P_2\notin  W^s(P_1)$ are different points. Hence $ \pi_x( \Phi^H_t Y_0)$ is strictly  decreasing in  $t>0$.
\end{proof}

\begin{lemma} \label{lem3}
Assume  $\{P_1,\cdots P_n\}\subset \Lambda_{u_+} $ and   $x_i\in \mathcal{D}(u_+) $ for any even $i$. Then	
 \begin{itemize}
	\item [(1)]  
\begin{align}\label{eq:lem3.3-1}
\Lambda_{u_+} 
	=&\, \{ P_1, P_2, \cdots, P_n\}  \cup    \Sigma(P_2,P_1) \cup\Sigma(P_2,P_3)\cup \cdots \cup  \Sigma(P_n,P_{n-1}) \cup\Sigma(P_n,P_1)  \\ \nonumber
	=&\, \{ P_1\}  \cup    \Sigma(P_2,P_1)  \cup \{P_2\}  \cup  \cdots  \cup\Sigma(P_n,P_{n-1})  \cup \{ P_n\}  \cup \Sigma(P_n,P_1).
\end{align}
	\item [(2)] If $i$ is odd, then  $u_+(y_1)>u_+(y_2) $ for any $ x_i\leqslant y_1< y_2 \leqslant x_{i+1} $ and $ u'_{+}(x)<0$ for any $ x\in (x_{i},x_{i+1})\cap \mathcal{D} (u_{+})$.
	\item [(3)] If $i$ is even, then $u_+(y_1)<u_+(y_2) $ for any $ x_i\leqslant y_1< y_2 \leqslant x_{i+1} $ and $ u'_{+}(x)>0$ for any $ x\in (x_{i},x_{i+1})\cap \mathcal{D} (u_{+})$.
\end{itemize}
\end{lemma}

\begin{proof} 
 	  (1) 
  Notice that $\{ P_1, P_2, \cdots, P_n\}\subset \Lambda_{u_+} $. 
 On one hand,  Lemma \ref{lem3.4++}  and \eqref{0-6}  imply that
 	$$
 	\Lambda_{u_+} \subset  \{ P_1, P_2, \cdots P_n\}  \cup    \Sigma(P_2,P_1) \cup\Sigma(P_2,P_3)\cup \cdots \cup  \Sigma(P_n,P_{n-1}) \cup\Sigma(P_n,P_1)   . 
 	$$
 	On the other hand,  we aim to show that   $\Sigma (P_{2}, P_{1}) \subset \Lambda_{u_+}$ and the proofs for the remaining inclusions follow similarly.

 	For any given $y_0\in (x_1,x_2)\cap \mathcal{D} (u_+)$,
 	  $Y_0:=(y_0,u_+'(y_0),u_+(y_0) )\in \Lambda_{u_+}$. Define 
 	\begin{equation}\label{eq:def-T-1}
 	T_1:= \inf A,\quad \ A:=\{t\in \R \ |\ \Phi_{t}^H Y_0 \in \Lambda_{u_+}  \}.
   	\end{equation}
   	 If $T_1>-\infty$, by the definition of $\Lambda_{u_+}$,  $T_1\in A$  and Proposition \ref{prop:A.6}, we have  $A=[T_1,+\infty)$,
thus we have  $\Phi_{T_1}^H Y_0 \in \Lambda_{u_+} $. In view of  $Y_0\in W^s(P_1)$, one gets that  $\Phi_{T_1}^H Y_0 \in \Lambda_{u_+}\cap W^s(P_1)$.

 Next we show that 
 	\begin{equation}\label{eq:geq-x2}
 	\pi_x (\Phi_{T_1}^H Y_0 )\geqslant x_{2}.
 	\end{equation}
Assume by contradiction that  $\pi_x (\Phi_{T_1}^H Y_0 )<x_{2}$.   Since  $\pi_x (\Phi_{T_1}^H Y_0 )\in (x_1,x_2),$
	 	by  Lemma \ref{lem:decreasing}, 
 	$$
 \pi_x\Big(	\Phi_{t}^H \circ  \Phi_{T_1}^H Y_0   \Big)\ \text{ is strictly decreasing   in $t>0$.}
 	$$
Take $y_1\in ( \pi_x (\Phi_{T_1}^H Y_0 ), x_{2})  \cap \mathcal{D}(u_+)$ and let $Y_1:= (y_1,u_+'(y_1),u_+(y_1) )\in (\Lambda_{u_+}\cap W^s(P_1))$.   Note that $Y_0, \Phi^H_{T_1} Y_0 ,Y_1 \in \Sigma(P_2,P_1)$. Proposition \ref{prop:prop-3.2} shows that $Y_0, \Phi^H_{T_1} Y_0 $ and $ Y_1$  lie on  $\Sigma(P_2,P_1)$.Lemma \ref{lem:decreasing} implies that $\Phi^H_t Y_1\in (\Lambda_{u_+}\cap W^s(P_1))$  and $\pi_x( \Phi^H_t Y_1)$ is strictly  decreasing in $t>0$.
Thus  there exist $\widetilde t_0$,  $\widetilde t_1>0$ such that  
$$
\Phi^H_{\widetilde t_1 } Y_1,\,\,\Phi^H_{\widetilde t_0 } \circ\Phi^H_{T_1} Y_0\in \Lambda_{u_+}, \quad \pi_x \big(\Phi^H_{\widetilde t_1 } Y_1\big)=\pi_x \big(\Phi^H_{\widetilde t_0 }\circ\Phi^H_{T_1}  Y_0\big).
$$
This implies that $ \Phi^H_{\widetilde t_1 } Y_1,\Phi^H_{\widetilde t_0 } \circ\Phi^H_{T_1} Y_0$ are the same point and  $\widetilde t_1  > \widetilde t_0  $.Thus  $Y_1=\Phi^H_{\widetilde t_0- \widetilde t_1  }\circ\Phi^H_{T_1} Y_0\in \Lambda_{u_+}$. This contradicts the definition of $T_1$ in \eqref{eq:def-T-1} since  $\widetilde t_0- \widetilde t_1+T_1<T_1$.

Note that  \eqref{eq:geq-x2} implies that
there exists $T_2\geqslant T_1$ such that $\pi_x (\Phi_{T_2}^H Y_0 )= x_2$ with $ \Phi_{T_2}^H Y_0,P_{2} \in \Lambda_{u_+}$. Thus $ \Phi_{T_2}^H Y_0,P_{2}  $ are the same point.
 This contradicts that $ \Phi_{T_2}^H Y_0\in W^s(P_1)$, $P_{2} \notin W^s(P_1)$ are different points.

 	Hence, we deduce that $T_1=-\infty$. This implies that  $ \{\Phi^H_t Y_0,t\in \R\} \subset \Lambda_{u_+} $. Notice that Lemma \ref{lem3.3++} shows the stable manifold $W^s(P_1)$ of $P_1$ is one-dimensional. Then for $n\geqslant 4$, by Proposition \ref{prop:prop-3.2} and Lemma \ref{lem3.4++}, we have  $\Sigma(P_2,P_1)=\{\Phi^H_t Y_0,t\in \R\} \subset \Lambda_+$. If $n=2$,  there exist $z_0 , z_1 \in \Sigma(P_2,P_1)$, such that  
	 $$
 \Sigma(P_2,P_1) =\{ \Phi_t^H z_0, t\in \R\}  \cup \{ \Phi_t^H z_1,t\in \R \} \subset \Lambda_{u_+}.
    $$
We complete the proof of (1).

 (2)   First, we show that $u'_{+}(x)\neq 0$ for any $ x\in (x_i,x_{i+1})\cap \mathcal{D} (u_{+})$.
 	  Assume by contradiction that there exists $x_0\in (x_i,x_{i+1})\cap \mathcal{D} (u_{+})$ such that $u'_{+}(x_0) =0 $. In view of   Lemma \ref{lem3.4++} shows $X_0\in \Sigma(P_{i+1},P_i) \subset M^0$ and thus $H(x_0,\nabla u_+(x_0),u_+(x_0) )=0 $. 
 	   Then we have 
 	  $$
 	  0=  \frac{1}{2} (  u_+'(x_0) )^2 +V(x_0) + \lambda  u_+ (x_0)= V(x_0) + \lambda  u_+ (x_0).
 	  $$
 	  This implies that 
 	  $$
 	  u_+(x_0)=-\frac{ V(x_0)}{\lambda}=\psi_1(x_0). 
 	  $$
 	  On the other hand, since $u_+(x)\geqslant \psi_1(x)$ and $u_+(x)$, $\psi_1(x) $ are  differentiable at $x_0$, we have 
 	  $$
 	   u_+'(x_0)=\psi'_1(x_0)=  \frac{-V'(x_0) }{\lambda} <0
 	  $$
 	  which contradicts  $u'_{+}(x_0) =0$.
 
In view of \eqref{eq:pf-Lem3.3-claim}, for any $x\in (x_{i},x_{i+1})\cap \mathcal{D} (u_{+})$ with odd $i$, 
 $$
 X:=  (x,u_+'(x), u_+(x))\in \Sigma(P_{i+1},P_i), \quad X\in \Lambda_{u_+}.
 $$ 
 From Lemma \ref{lem:decreasing}  $ x(t):= \pi_x( \Phi^H_t X)$ is strictly  decreasing with respect to $t>0$. Therefore, the right derivative $x'_+(0)\leqslant 0$. Thus  by  $\dot x(0)=p(0)=u'_+(x)$ and $u'_{+}(x)\neq 0$ for any $ x\in (x_i,x_{i+1})\cap \mathcal{D} (u_{+})$. We conclude that  $u'_{+}(x)<0$ for any $ x\in (x_{i},x_{i+1})\cap \mathcal{D} (u_{+}) $.  Hence, for any  $ x_i\leqslant y_1< y_2 \leqslant x_{i+1} $, $Y_1$, $Y_2\in  \Sigma(P_{i+1},P_i)=\{ \Phi_t^H z_0, t\in \R  \} \subset \Lambda_{u_+}$. The definitions of 
 $Y_1$ and $Y_2$ are completely analogous to that of $Y_0$. 
  Then there exists $t_1>0$ such that $  Y_1=\Phi_{t_1}^H(Y_2)$.  Along the orbits of $\Phi_t^H$, we have $\dot u=p^2\geqslant 0$.  Then we get that $u_+(y_1)>u_+(y_2) $.

(3) We omit the proof since it is quite similar to the one of (2).
\end{proof}

 \begin{remark}\label{rem:lem3}
 	If $\{P_i,P_{i+1} \} \subset  \Lambda_{u_+}$ for some $i\in\{1,\cdots,n\}$  with  $x_i,x_{i+1}\in \mathcal{D}(u_+)$, then 
 	$$
 	\Sigma(  P_{i+1},P_i )   \subset \Lambda_{u_+} , \, \text{when}\ i  \ \text{is odd}; \quad \Sigma( P_i, P_{i+1} )   \subset \Lambda_{u_+}, \, \text{when}\ i  \ \text{is even},
 	$$
 	and Lemma \ref{lem3} (2), (3) still hold.
 \end{remark}

 \subsection{Proof of Theorem \ref{thm:2-}}
 The proof of Theorem \ref{thm:2-} is a direct consequence of the following lemma.
\begin{lemma}\label{lem:C-11}
	Assume $\lambda<\lambda_1<0 $. Then $u_+$ is of class $C^{1,1}$ on $\mathbf{T}$ and  $\tilde{\mathcal{N}}_{u_+}=\Lambda_{u_+}$.
\end{lemma}
\begin{proof}
First,  by  Lemma \ref{lem2}, we have that $\{P_1,\cdots, P_n\}\subset \Lambda_{u_+}$  and  $u_+$ is differentiable at $x_i$, $i=1,2,\cdots,n$. Then Lemma \ref{lem3} shows that 
$$
\Lambda_{u_+} = \{ P_1, P_2, \cdots, P_n\}  \cup    \Sigma(P_2,P_1) \cup\Sigma(P_2,P_3)\cup \cdots \cup  \Sigma(P_n,P_{n-1}) \cup \Sigma(P_n,P_1) .
$$
This yields that $\Phi_t^H \Lambda_{u_+}=\Lambda_{u_+}$ for any $t\in \R$. Thus applying Proposition \ref{lem:RWY+}, we get that  
$$
\tilde{\mathcal{N}}_{u_+}=\tilde{\Sigma}_{u_+}=\bigcap_{t\geqslant 0}\Phi^H_{t}(\Lambda_{u_+})=\Lambda_{u_+}.
$$
By the definition of $\tilde{\mathcal{N}}_{u_+}$, we deduce that $u_-(x)=u_+(x)$ for any $x\in \T$. Hence, by the semi-concavity of $u_-$ and semi-convexity of  $u_+$, we obtain that $u_+$ is of class $C^{1,1}$ on $\mathbf{T}$. 
\end{proof}

%

\section{Proof of Main Result \ref{thm:2}}
 
 In this section, we always assume $\lambda <\lambda_1 $. 
  \subsection{Preliminaries for the proof of Main Result \ref{thm:2}}

 As compared with Lemma \ref{lem1}, we provide an alternative construction of a viscosity supersolution of \eqref{0-3}, which better serves our later arguments.
  
\begin{lemma}
	Let
	\begin{equation}\label{def:eq:k0-lambda}
k_0=k_0(\lambda):=\frac{1 }{-2 \lambda \max\{ 2\lambda^2 , \|V''(x)\|_\infty \} }  
	\end{equation} 
and let
	$$
 \psi_2(x):= \frac{-V(x)  }{\lambda} +\frac{1}{2} k_0 (V'(x))^2  , \quad x\in \mathbf{T}.
	$$
Then  $\psi_2$ is a classical supersolution of equation \eqref{0-3}. Moreover
	 \begin{equation}\label{eq:u_+-low-bounded}
	 u_+(x) \geqslant \psi_2(x), \quad \forall x\in\T.
 \end{equation}
\end{lemma}
\begin{proof}
Note that 
$$
 \psi_2'(x) = -\frac{1}{\lambda} V'(x)+ k_0\cdot V'(x) V''(x).
$$
Thus, by direct computation we have
	\begin{align*}
		  \frac{1}{2} ( \psi_2'(x) )^2 +V(x) + \lambda \psi_2 (x) 
		  = &\,  \frac{1}{2}  \Big(- \frac{1}{\lambda}+ k_0   V''(x)\Big    )^2\cdot (V'(x))^2 +\frac{\lambda}{2} k_0 (V'(x))^2  \\
		 = &\,   \frac{1}{2} \Big(  ( -\frac{1}{\lambda}+ k_0 V'' (x)    )^2 +\lambda k_0 \Big) \cdot (V'(x))^2
		 \\
		  \geqslant &\,  \frac{1 }{2} \Big[\frac{1}{4\lambda^2}   -\frac{1}{4\lambda^2} \Big] \cdot (V'(x))^2\\
		 = &\, 0,
		  \end{align*}
		  where the last inequality holds since 
		  $$
		| k_0 V'' (x)| \leqslant k_0\|  V''\|_\infty \leqslant -\frac{1}{2\lambda}, \quad  -\frac{1}{\lambda}+ k_0 V'' (x) \geqslant - \frac{1}{2\lambda} , \quad  \lambda k_0\geqslant  -\frac{1}{4\lambda^2}.
		  $$
	  Hence $\psi_2(x)$ is a classical  supersolution of equation \eqref{0-3} on $\T$.
		  
		 Applying  Proposition \ref{prop:comparison-decreasing}, since $u_+$ is  a viscosity subsolution, then $ u_+(x) \geqslant \psi_2(x)$.
	  This completes the proof.
\end{proof}

Now, we focus on the interval $[x_1,x_2]$.  Notice that $\lambda<\lambda_1=-2 \sqrt{ \max_{x\in \mathbf{T}} V''(x) }  <0 $. Then 
$$
0\leqslant  V(x_1)-V(x_2) \leqslant \frac{1}{2} \max_{x\in \T} V''(x) \cdot(x_1-x_2)^2  =\frac{1}{8} \lambda_1^2 \cdot  (x_1-x_2)^2,
$$
which implies that
$$
 \frac{2(V(x_1) -V(x_2))}{\lambda^2(x_2-x_1)}  \leqslant \frac{1}{4} (x_2-x_1).
$$
Define
$$
x^*:= \frac{x_1+x_2}{2} + \frac{2(V(x_2) -V(x_1))}{\lambda^2(x_2-x_1)}  \in (x_1 , x_2 ). 
$$
Recall that $\varphi_1$ and $\varphi_2$ are defined in Lemma \ref{lem1}.
\begin{lemma}
	$\varphi_1(x)\equiv \widetilde \varphi_1(x)$ for all $x\in[x_1,x^*]$; 	$\varphi_2(x)\equiv \widetilde \varphi_2(x)$ for all $x\in[x^*,x_2]$.
\end{lemma}
\begin{proof}
	On one hand,  for  $|x-x_1|\leqslant \pi$, we have
	$$
	\varphi_1(x)=\min_{n\in \mathbf{Z}} \widetilde\varphi_1 (x+2n\pi)=- \frac{V(x_1) }{\lambda}  -\frac{\lambda }{4    }\min_{n\in \mathbf{Z}} (x+2n\pi-x_1)^2= - \frac{V(x_1) }{\lambda}  -\frac{\lambda }{4    }(x-x_1)^2=\widetilde \varphi_1(x).
	$$
	Since $x^*< \frac{x_1+x_2}{2} $ implies that $x^*-x_1<\frac{x_2-x_1}{2}< \pi$, then we conclude that 	$\varphi_1(x)\equiv \widetilde \varphi_1(x)$ for all $x\in[x_1,x^*]$.
	
	On the other hand,  for  $|x-x_2|\leqslant  \pi$, we get that
	$$
	\varphi_2(x)=\min_{n\in \mathbf{Z}} \widetilde\varphi_2 (x+2n\pi)=- \frac{V(x_2) }{\lambda}  -\frac{\lambda }{4    }\min_{n\in \mathbf{Z}} (x+2n\pi-x_2)^2= - \frac{V(x_2) }{\lambda}  -\frac{\lambda }{4    }(x-x_2)^2=\widetilde \varphi_2(x).
	$$
	Note that $\min\{ \varphi_1(x), \varphi_2(x)\} \geqslant u_+(x)$ for any $x\in\T$  and   $\varphi_1(x_1)=u_+(x_1)$ by Lemma \ref{lem2}. This implies that
\begin{align*}
	-\frac{V(x_1)}{\lambda}=\varphi_1(x_1)=u_+(x_1) \leqslant  &\, \varphi_2(x_1)\leqslant \min\{ \widetilde \varphi_2(x_1),\widetilde \varphi_2(x_1+2\pi) \}\\
	=&\, \min\Big\{ - \frac{V(x_2) }{\lambda}  -\frac{\lambda }{4    }(x_1+2\pi-x_2)^2, - \frac{V(x_2) }{\lambda}  -\frac{\lambda }{4    }(x_1-x_2)^2 \Big\}.
\end{align*}
this yields that 
$$
 V(x_1)-V(x_2) \leqslant \frac{\lambda^2 }{4    } \min\Big\{ (x_1+2\pi-x_2)^2,   (x_1-x_2)^2  \Big\}.
$$
 Thus, we get that
	\begin{align*}
			x_2-x^*=&\, \frac{x_2-x_1}{2} + \frac{2(V(x_1) -V(x_2))}{\lambda^2(x_2-x_1)}\\
			 \leqslant &\, \frac{x_2-x_1}{2} +  \frac{1}{2(x_2-x_1)}  \min\Big\{ (x_1+2\pi-x_2)^2,   (x_1-x_2)^2  \Big\}\\
			= &\, \begin{cases}
				x_2-x_1, \quad & 0<x_2-x_1\leqslant \pi,\\
				\frac{x_2-x_1}{2} +  \frac{(x_1+2\pi-x_2)^2}{2(x_2-x_1)},  \quad & x_2-x_1\in  (\pi,2\pi),
			\end{cases}
	\end{align*}
 where 
 $$
   \frac{x_2-x_1}{2} +  \frac{(x_1+2\pi-x_2)^2}{2(x_2-x_1)} = \pi+ \frac{(x_2-x_1-\pi)(x_2-x_1-2\pi)}{x_2-x_1}<\pi. 
   $$
Then we conclude that 	$\varphi_2(x)\equiv \widetilde \varphi_2(x)$ for any $x\in[x^*,x_2]$.
\end{proof}

\begin{lemma}
	 $\min\{	\varphi_1(x) , \varphi_2 (x) \}=  \min\{ \widetilde \varphi_1(x) , \widetilde \varphi_2 (x) \}$ for all $x\in [x_1,x_2]$.
\end{lemma}  
\begin{proof}
For $x\in [x_1,x^*]$,   $\widetilde \varphi_2 (x)    \geqslant  \widetilde \varphi_2 (x^*) = \widetilde \varphi_1 (x^*)\geqslant \widetilde \varphi_1(x) $.  The function
\begin{align*}
	\widetilde \varphi_2(x+2\pi)- \widetilde \varphi_1(x) =&\,  -\frac{\lambda}{4}((x_1-x_2+2\pi)(2x+2\pi-x_1-x_2))- \frac{V(x_2)-V(x_1)}{\lambda} 
\end{align*}
 is increasing in $x\in [x_1,x^*]$. Then by  Lemma \ref{lem2}, one obtains that
 $$
  \widetilde \varphi_2(x+2\pi)- \widetilde \varphi_1(x) \geqslant  \widetilde \varphi_2(x_1+2\pi)- \widetilde \varphi_1(x_1) \geqslant \varphi_2(x_1+2\pi)- u_+(x_1)  \geqslant 0.
  $$
And for  $x\in [x_1,x^*]$, from $\widetilde \varphi_2(x+2n\pi) \geqslant \widetilde \varphi_2(x+2\pi)$ for $n\geqslant 1$ and $\widetilde \varphi_2(x+2n\pi) \geqslant \widetilde \varphi_2(x)$ for $n\leqslant 0$, we have 
$$
\varphi_2(x)=\min_{n\in \mathbf{Z}}\widetilde \varphi_2 (x+2n\pi)  =\min\{ \widetilde \varphi_2(x),\widetilde \varphi_2(x+2\pi) \} \geqslant \widetilde \varphi_1(x).
$$
It implies that
$$
\min\{	\varphi_1(x) , \varphi_2 (x) \}= \widetilde \varphi_1(x)= \min \{\widetilde	\varphi_1(x) , \widetilde \varphi_2 (x)  \}.
$$

For $x\in [x^*,x_2]$, $\widetilde \varphi_1 (x)    \geqslant  \widetilde \varphi_1 (x^*) = \widetilde \varphi_2 (x^*)\geqslant \widetilde \varphi_2(x) $. The function 
 \begin{align*}
	\widetilde \varphi_1(x-2\pi)- \widetilde \varphi_2(x) =&\,  -\frac{\lambda}{4}((x_2-x_1-2\pi)(2x-2\pi-x_1-x_2))- \frac{V(x_1)-V(x_2)}{\lambda} 
\end{align*}
 is decreasing in $x\in [x^*,x_2]$. Then  by  Lemma \ref{lem2}, one obtains that
 $$
 \widetilde \varphi_1(x-2\pi)- \widetilde \varphi_2(x) \geqslant  \widetilde \varphi_1(x_2-2\pi)- \widetilde \varphi_2(x_2) \geqslant  \varphi_1(x_2-2\pi)- u_+(x_2)\geqslant 0.
 $$
And  for  $x\in [x^*,x_2]$, by $\widetilde \varphi_1(x+2n\pi) \geqslant \widetilde \varphi_1(x)$ for $n\geqslant 0$ and $\widetilde \varphi_1(x+2n\pi) \geqslant \widetilde \varphi_1(x-2\pi)$ for $n\leqslant -1$, we get that
$$
\varphi_1(x)=\min_{n\in \mathbb{Z}}\widetilde \varphi_1 (x+2n\pi)  =\min\{ \widetilde \varphi_1(x),\widetilde \varphi_1(x-2\pi) \} \geqslant \widetilde \varphi_2(x),
$$
which implies that
$$
\min\{	\varphi_1(x) , \varphi_2 (x) \}= \widetilde \varphi_2(x)= \min \{\widetilde	\varphi_1(x) , \widetilde \varphi_2 (x)  \}.
$$	
\end{proof}

As an consequence, $ \min\{	\varphi_1(x)-u_+(x), \varphi_2(x)-u_+(x) \}= \min\{	\varphi_1(x) , \varphi_2 (x) \}-u_+(x)=\min\{\widetilde	\varphi_1(x)-u_+(x), \widetilde \varphi_2(x)-u_+(x) \} $ implies that
\begin{equation}\label{eq:def-rho(x)}
\begin{split}
\rho(x) :=&\, \begin{cases}
\min\{	\varphi_1(x)-u_+(x), \varphi_2 (x)-u_+(x) \}, \quad & x\in[x_1,x_2], \\ 0, \quad & x\in \mathbf{T}\backslash [x_1,x_2],
\end{cases}
\\
=&\, \begin{cases}
  -\frac{\lambda }{4    }(x-x_1)^2- \frac{V(x_1) }{\lambda}	-u_+(x), \quad &x\in[x_1,x^*], \\
  -\frac{\lambda }{4    }(x-x_2)^2 -\frac{V(x_2) }{\lambda}-u_+(x), \quad & x\in[x^* ,x_2], \\
	   0, \quad & x\in \mathbf{T}\backslash [x_1,x_2].
\end{cases} 
\end{split}
\end{equation}

\begin{lemma}\label{lem:rho}
$\rho(x)>0$  for all $x\in (x_1,x_2).$
\end{lemma}
\begin{proof}
Recall the proof of Lemma \ref{lem1}. For $x\in   \T \backslash{\{x_i\}}$, we deduce that 
	\begin{equation}\label{eq:pf-rho>0-1}
		\frac{1}{2} (  \varphi_i'(x) )^2 +V(x)+ \lambda  \varphi_i (x) 
		<  0, \quad   i=1,2.
	\end{equation}
Note that $\varphi_i \geqslant u_+$,  $H(x,u_+'(x),u_+(x))=\frac{1}{2} (  u_+'(x) )^2 +V(x)+ \lambda  u_+ (x)  =0$ on $\T$, and that  $u_+$ is of class $C^{1,1}$, both $\varphi_1(x)$ and  $\varphi_2(x)$ are semi-conave. Suppose that there exists $x_0\in (x_1,x_2)$ satisfying
	$\rho(x_0)=\varphi_i(x_0)-u_+(x_0) =0$ for $i=1$ or 2. 	
	Then $\varphi_i$ is differentiable at $x_0$ and $\varphi_i'(x_0)=u_+'(x_0)$ implies that  $0=H(x,u_+'(x),u_+(x))=H(x,\varphi_i '(x),\varphi_i(x))$ which makes a contradiction with \eqref{eq:pf-rho>0-1}.
	Hence, we conclude that $\rho(x)>0$ for any $x\in (x_1,x_2).$  
\end{proof}

Let
	\begin{equation}\label{eq:def-B}
	B(x):= \frac{\partial H}{\partial p}(x, u'_+(x),u_+(x) )=u_+'(x), \quad  \quad x\in \mathbf{T} .
	\end{equation}

\begin{lemma}
	  $B(x) <0 $ for all $x\in (x_1,x_2)$.
\end{lemma}	
\begin{proof}
	It is a direct consequence of Lemma \ref{lem3} (2) and  Lemma \ref{lem:C-11}.
\end{proof}

\begin{lemma}\label{eq:lem-M0(lambda)}
There exists $M_0(\lambda)>0$ such that
	$$
		0\leqslant \frac{\rho(x)}{B^2(x)} <M_0(\lambda ), \quad \forall   x\in (x_1,x_2).
	$$
\end{lemma}
\begin{proof}
For any $x\in (x_1,x_2)$, there are two possibilities:

(1) $x\in (x^*,x_2)$: 
 define
$$
g(u):=\frac{a-u}{b-\lambda u}, \quad  g'(u)=\frac{-(b-\lambda u)-(a-u)(-\lambda )}{(b-\lambda u)^2}= \frac{a\lambda-b}{(b-\lambda u)^2},\quad u\in \R,
$$
where $a= -\frac{\lambda }{4   }(x-x_2)^2 -\frac{V(x_2) }{\lambda}$, $b=-V(x)$. Since
\begin{align*}
a\lambda-b=&\, \Big( -\frac{\lambda }{4 }(x-x_2)^2 -\frac{V(x_2)}{\lambda} \Big)\cdot \lambda +V(x)\\
      =&\, V(x)-V(x_2)-\frac{\lambda^2 }{4 }(x-x_2)^2 \\
      \leqslant &\, \frac{1}{2} \max_{x\in \mathbf{T}} V''(x) \cdot (x-x_2)^2 -\frac{\lambda^2 }{4 }(x-x_2)^2\\
      \leqslant &\,  
    -\frac{1}{8} \lambda_1^2 (x-x_2)^2 
      \\
       \leqslant  &\, 0,
\end{align*}
then $g(\cdot)$ is a non-increasing function on $\R$. By Theorem \ref{thm:2-}, $u_+\in C^{1,1}(\mathbf{T},\R)$, and thus one gets that 
$$
-V(x)- \lambda u_+ (x)  = \frac{1}{2}     (u_+'(x) )^2 , \quad 
    \forall x\in \mathbf{T}.
$$ 
This implies that
	\begin{align*}
		0\leqslant \frac{\rho(x)}{B^2(x)}=&\, \frac{  -\frac{\lambda }{4  }(x-x_2)^2 -\frac{V(x_2) }{\lambda} - u_+(x)}{ ( \quad  u_+'(x)   \quad )^2} \\
			= &\,  \frac{  -\frac{\lambda }{4}(x-x_2)^2 -\frac{V(x_2) }{\lambda} - u_+(x)}{ 2(-V(x) - \lambda u_+(x) ) }
			  =\frac{1}{2} g(u_+(x)).  
		\end{align*}
Since $g(\cdot)$ is non-increasing, by \eqref{eq:u_+-low-bounded}\, and $ V(x)>V(x_2)$ for any $x\in (x^*,x_2)$, we obtain that 
		\begin{align*}
	g(u_+(x))  \leqslant  	 &\, g\Big (\frac{-V(x)}{\lambda} +\frac{1}{2} k_0 (V'(x))^2   \Big)  \\ 
		= &\,  \frac{  -\frac{\lambda }{4 }(x-x_2)^2  +\frac{V(x)-V(x_2)}{\lambda} - \frac{1}{2}k_0 (V'(x))^2}{-\frac{1}{2} \lambda k_0 (V'(x))^2}
		\leqslant \frac{(x-x_2)^2}{2  k_0  (V'(x))^2}
		 + \frac{1}{\lambda},
	\end{align*}
where $k_0$ is as in \eqref{def:eq:k0-lambda}. 
	Since $V''(x_2)\neq 0$, then 
	$$
	\lim_{x\to x_2^-} \frac{(x-x_2)^2}{ (V'(x))^2 }= \frac{1}{(V''(x_2))^2},
	$$
	which implies that  $	\frac{(x-x_2)^2}{ (V'(x))^2 } $ is bounded on $[x^*,x_2)$.	
Hence there exists a constant $M_0(\lambda)$ depending  only on $\lambda$, $V(x)$ and  $[x_1,x_2]$ such that
$$
		0\leqslant \frac{\rho(x)}{B^2(x)} < M_0(\lambda).
		$$
		
(2)	$x\in (x_1,x^*)$: define
	$$
	g_1(u):=\frac{a-u}{b-\lambda u},\quad a= -\frac{\lambda }{4   }(x-x_1)^2 -\frac{V(x_1) }{\lambda} , \quad  b=-V(x). 
	$$
Thus,  since $g_1(\cdot)$ is a non-increasing function on $\R$ and $\lim_{x\to x_1^+} \frac{(x-x_1)^2}{ (V'(x))^2 }= \frac{1}{(V''(x_1))^2} $, we get that 
		\begin{align*}
		0\leqslant \frac{\rho(x)}{B^2(x)}= &\, \frac{ -\frac{\lambda }{4  }(x-x_1)^2-\frac{V(x_1)}{\lambda} -u_+(x)}{( u_+'(x)  )^2}  = \frac{-\frac{\lambda }{4  }(x-x_1)^2-\frac{V(x_1)}{\lambda}-u_+(x)}{2(-V(x)- \lambda u_+(x)) } \\
		=&\, \frac{1}{2} g_1(u_+(x)) \leqslant  \frac{1}{2} g_1\Big (\frac{-V(x)}{\lambda} +\frac{1}{2} k_0 (V'(x))^2   \Big) \\
		\leqslant &\,\frac{1}{2}  \Big( \frac{(x-x_1)^2}{2  k_0  (V'(x))^2}+ \frac{ (x-x_1)^2\cdot  \| V'' \|_\infty }{ \lambda^2 k_0 (V'(x))^2}  + \frac{1}{\lambda} \Big)  \\
				= &\,  \frac{(x-x_1)^2}{ (V'(x))^2}\cdot  \frac{1}{2k_0} \Big( \frac{1}{2} +   \frac{1}{\lambda^2}\| V'' \|_\infty \Big)   +\frac{1}{2\lambda}\\
		< &\,  M_0(\lambda).
	   \end{align*}
	  This completes the proof. 
\end{proof}

\medskip
\begin{lemma}\label{lem:estimate-subsolution}
	\begin{equation}\label{eq:ma2-pf-subsolution}
	\lambda  \rho(x)+ u_+'(x) \cdot  \rho^{\prime }(x)  \leqslant   - \frac{1}{2}    (\rho'(x) )^2, \quad \text{for a.e.} \ x\in [x_1, x_2].
	\end{equation}	
	\end{lemma} 
	\begin{proof}
		Since the Hamiltonian is convex with respect to the momentum variable, the pointwise minimum of finitely many viscosity subsolutions is again a viscosity subsolution. 
	By Lemma \ref{lem1}, $\varphi_1$ and $\varphi_2  $ are two viscosity subsolutions of \eqref{0-3}, implying that 
	$$
	\min\{\varphi_1(x),\varphi_2(x)\}= u_+(x)+ \rho(x) ,\quad   \forall x\in [x_1,x_2]
	$$
	 is also a viscosity subsolution of \eqref{eq:HJs}. 
	 Thus for a.e. $x\in \mathbf{T}$, we have 
	\begin{align*}
	0\geqslant &\,  \frac{1}{2} ( u_+'(x)+   \rho'(x))^2+V(x) + \lambda (u_+(x)+ \rho(x))\\
	 =  &\, \frac{1}{2} (u_+'(x))^2 +V(x)  + \lambda u_+(x)  + \Big( \frac{1}{2}      \cdot (\rho'(x))^2+ u_+'(x) \cdot \rho'(x) + \lambda \rho(x) \Big)\\
		=&\, \frac{1}{2}    (\rho'(x))^2+ u_+'(x) \cdot \rho'(x) + \lambda \rho(x) ,
	\end{align*}
	which implies that 
	$$
	\lambda  \rho(x)+ u_+'(x)  \cdot  \rho^{\prime }(x)  \leqslant   - \frac{1}{2}  (\rho'(x) )^2, \quad  \text{for a.e.} \ x\in [x_1, x_2].
	$$		\end{proof}

\subsection{Proof of Main Result \ref{thm:2}}
We will apply Theorem \ref{thm:1} to prove  Main Result \ref{thm:2}. Thus, the key point is to construct a $\mathcal{T}$-periodic invariant set and a $\mathcal{T}$-periodic viscosity subsolution satisfying assumptions (a) and (b) in Theorem \ref{thm:1}. 

Let $\mathcal{T}>0$ be arbitrary but fixed. 
Take any $x_0\in (x_1,x_2)$. We construct the  $\mathcal{T}$-periodic invariant set $S$ first. 
Define
\begin{equation}\label{eq:def-S}
S:= \bigcup_{n\in \mathbf{Z}} \Phi^H_{n\mathcal{T}} (x_0,u_+'(x_0), u_+(x_0) ) \bigcup \mathcal{B} , \quad \mathcal{B}=\Big\{(x,u_+'(x),u_+(x)): x\in \mathbf{T} \backslash (x_1,x_2)\Big\}.
\end{equation}
Note that set $\mathcal{B}$ is $\Phi_t^H$-invariant. Due to Lemma \ref{lem3} (1),  $(x_0,u_+'(x_0), u_+(x_0) )\in \Sigma(P_2,P_1)$ and  $\Phi^H_{s} (x_0,u_+'(x_0), u_+(x_0) ) \in \Sigma(P_2,P_1) \subset \Lambda_{u_+}
$ for any $s\in \R$.   From Lemma \ref{lem:C-11} we have $ \Lambda_{u_+}=N_{u_+}$.  Thus $S\subset N_{u_+}$.
Notice that 
$$
\Phi^H_\mathcal{T} S= \bigcup_{n\in \mathbf{Z}} \Phi^H_{(n+1)\mathcal{T}} (x_0,u_+'(x_0), u_+(x_0) ) \bigcup \Phi^H_{\mathcal{T}}\mathcal{B}= S.
$$
We also have $\Phi_t^H(x_0,u_+'(x_0), u_+(x_0) ) \notin S$ for all $t\in  (0,\mathcal{T})$. Otherwise, $(x_0,u_+'(x_0), u_+(x_0) )$ is a periodic point which contradicts $(x_0,u_+'(x_0), u_+(x_0) ) \in  \Sigma(P_2,P_1)$. Thus, 
$$
 \Phi^H_\mathcal{T} S=S, \quad \text{and} \quad  \Phi^H_t S \cap S =\mathcal{B}  , \quad \forall \, t\in  (0,\mathcal{T}).
$$
Hence, $S$ satisfies   $(a')$ in Theorem \ref{thm:1}.

Next, we  construct the viscosity subsolution as follows.
\begin{lemma}\label{lem:thm2-mainlem}
	Let
	$$
 k:=\frac{2\pi}{\mathcal{T}}, \quad \text{and} \quad 0<\epsilon \leqslant \min\Big\{  \frac{-2\lambda}{M_0(\lambda )\cdot(2k-\lambda)^2}, \frac{\lambda^2}{2( 2k-\lambda )^2} \Big\}.
$$
Let
	$$
   G(x,t):=k\cdot F( x)+k\cdot  t-\frac{\pi}{2},  \quad
   F(x):=\int_{x_0}^ x \frac{1}{-  u_+'(\tau) } \ d \tau ,\quad \forall x\in (x_1, x_2). 
	$$
Then
		\begin{equation}\label{eq:def-w(x,t)}
	w(x,t):=\begin{cases}
		u_+(x) + \epsilon \rho(x)\cdot  \big(1+  \sin G(x,t) \big), \quad  & x\in   (x_1,x_2),\\
		u_+(x), \quad & x\in \mathbf{T} \backslash (x_1,x_2),
	\end{cases} 
		\end{equation}
	is
a viscosity subsolution  of \eqref{DHJ} satisfying $w(\cdot ,t)=w(\cdot,t+\mathcal{T}) $ for all $ t\in \R.$  
\end{lemma}

\begin{proof}
 It is clear that $w(x,t)$ is $\mathcal{T}$-periodic. 
 We divide the rest proof  into two steps.
 
\medskip

 \noindent\textbf{Step 1:} 
   Note that for any $ x\in (x_1,x^* ) \cup ( x^*, x_2) $, one gets that
\begin{align*}
	w_t(x,t) =&\,  \epsilon \rho(x) k  \cos G(x,t),  \\
	w_x(x,t) =&\,  u_+'(x)+ \epsilon \rho(x) k F'(x) \cos G(x,t)   + \epsilon \rho^{\prime }(x) (1+ \sin G(x,t)).  
\end{align*}
This implies that for any $ x\in (x_1,x^* ) \cup ( x^*, x_2) $, we have 
\begin{align*}
 \mathcal{F}(x,t):=&\, w_t(x,t) + \frac{1}{2} (w_x(x,t) )^2+V(x) + \lambda  w(x,t)   \\
 = &\, \frac{1}{2} (u_+'(x))^2 +V(x)+ \lambda  u_+(x) + \epsilon \lambda \rho(x)  (1+ \sin G(x,t) )  \\  &\,  + \epsilon \rho(x) k  \cos G(x,t)
 + \frac{1}{2} (w_x(x,t)-  u_+'(x))^2  + u_+'(x) \cdot(w_x(x,t)-  u_+'(x)) \\
 =&\, \epsilon \lambda \rho(x)  (1+ \sin G(x,t) ) +  B(x)\epsilon \rho^{\prime }(x) (1+ \sin G(x,t) )  \\
 &\,  +\frac{1}{2} (w_x(x,t)-  u_+'(x))^2 + B(x) \epsilon \rho(x) k F'(x) \cos( G(x,t))      + \epsilon \rho(x) k  \cos G(x,t)\\ 
 =&\,  \frac{1}{2} (w_x(x,t)-  u_+'(x))^2 +  \epsilon (\lambda \rho(x) +B(x) \rho^{\prime }(x)) \cdot (1+ \sin G(x,t)).
 \end{align*}
Moreover, by the following calculations
\begin{align*}
	 &\, \frac{1}{2} (w_x(x,t)-  u_+'(x))^2 \\
	 = &\, \frac{1}{2}\Big( \epsilon \rho(x) k F'(x) \cos G(x,t)    + \epsilon \rho^{\prime }(x) (1+ \sin G(x,t) )  \Big)^2 \\
	 \leqslant &\, \frac{\epsilon^2}{2}  \Big( \rho^2(x)  \frac{k^2}{B^2(x)}\big(1- \sin G(x,t) \big)  + \frac{2k\rho(x) |\rho'(x)| }{|B(x)|}  +2 (\rho'(x))^2  \Big)  \cdot \Big(1+ \sin G(x,t) \Big)  \\
	 \leqslant &\,   \epsilon^2  \Big[  \frac{ k^2 \rho^2(x) }{B^2(x)}  + \frac{k\rho(x) |\rho'(x)| }{|B(x)|}  + (\rho'(x))^2  \Big] \cdot \Big(1+ \sin G(x,t)\Big),
\end{align*} 
we obtain that
\begin{align*}
&\,\mathcal{F}(x,t)
 = w_t(x,t) + \frac{1}{2} (w_x(x,t) )^2+V(x)+ \lambda  w(x,t) \\
\leqslant &\,\epsilon \Big(1+ \sin G(x,t) \Big) \cdot \Big(\Big( \frac{ k^2 \rho^2(x) }{B^2(x)}  + \frac{k\rho(x) |\rho'(x)| }{|B(x)|}  + (\rho'(x))^2 \Big)\cdot \epsilon + \lambda \rho(x) +B(x) \rho^{\prime }(x)\Big).
\end{align*}

\medskip	
 \noindent\textbf{Step 2:} 
 It suffices to consider the situation on $(x_1,x_2)$, since $w=u_+$ is already a viscosity subsolution outside the interval.
 We divide the estimate of $\mathcal{F}(x,t)$ into two cases:

 For any fixed $x\in  (x_1,x_2)$ satisfying
	$$
	|B(x) \cdot  \rho^{\prime }(x)| \leqslant -\frac{1}{2}\lambda \rho(x),
	$$
	we deduce that  
	\begin{align*}
		\mathcal{F}(x,t)\leqslant &\, \epsilon  \Big(1+ \sin G(x,t)\Big) \cdot \Big(\Big(  k^2- \frac{1}{2}k\lambda +\frac{1}{4}\lambda^2  \Big) \frac{ \rho^2(x) }{B^2(x)}   \cdot \epsilon +\frac{1}{2} \lambda \rho(x) \Big)\\
		\leqslant &\, \epsilon  \Big(1+ \sin G(x,t)\Big)\cdot\rho(x) \cdot \Big(( k -\frac{1}{2} \lambda)^2 \frac{\rho(x) }{B^2(x)}   \cdot \epsilon +\frac{1}{2} \lambda  \Big) \\
		\leqslant &\,  \epsilon  \Big(1+ \sin G(x,t)\Big)\cdot\rho(x) \cdot \Big( M_0\cdot ( k -\frac{1}{2} \lambda)^2    \cdot \epsilon +\frac{1}{2} \lambda  \Big)\\
		\leqslant &\, 0,
	\end{align*}
	where  the last inequality holds due to
	$$
	\epsilon\leqslant  \frac{-2\lambda}{M_0(\lambda )(2k-\lambda)^2}.
	$$
	
For any fixed $x\in  (x_1,x_2)$ satisfying
	$$
	|B(x) \cdot  \rho^{\prime }(x)| > -\frac{1}{2}\lambda \rho(x),
	$$
   by \eqref{eq:ma2-pf-subsolution} we have
   \begin{align*}
		\mathcal{F}(x,t)\leqslant &\, \epsilon  \Big(1+ \sin G(x,t)\Big) \cdot \Big(\Big(  1-  \frac{2k}{\lambda} \Big) ^2(\rho'(x))^2  \cdot \epsilon-\frac{1}{2} (\rho'(x))^2 \Big) \\
		= &\,  \epsilon  \Big(1+ \sin G(x,t)\Big) \cdot \Big(\Big(  1-  \frac{2k}{\lambda} \Big) ^2  \cdot \epsilon-\frac{1}{2} \Big)(\rho'(x))^2  \\
		\leqslant &\, 0,
	\end{align*}
where  the last inequality holds since
	$$
	\epsilon\leqslant  \frac{\lambda^2}{2( 2k-\lambda )^2}.
	$$

So far, we have proved that
$$
\mathcal{F}(x,t)\leqslant 0, \quad    \forall x\in \mathbf{T}\backslash \{x^*\},\ t\in \R, 
$$
which means that $w$ is an almost everywhere subsolution. Since $H(x,p,u)$ is convex  with respect to $p$ and  $w$ is Lipschitz function, then an almost everywhere subsolution is a viscosity subsolution.
\end{proof}

In order to prove  Main Result \ref{thm:2} by  applying Theorem \ref{thm:1}, it suffices to show the following lemma.

\begin{lemma}
Let $w(x,t)$ be as in Lemma \ref{lem:thm2-mainlem}. Then $w(x,t)\geqslant u_+(x)$ for any $(x,t)\in \T\times \R$ and
$$
\{x\in \T\ |\ w(x,0)=u_+(x)\} = \pi_x S.
$$
\end{lemma}

\begin{proof}
By the definition of $w$ and Lemma \ref{lem:rho}, it is clear that  $  w(x,t)\geqslant u_+(x)$ for any $(x,t)\in \T\times \R$. Next, we show that
    $$
   \{x\in \T\ |\ w(x,0)=u_+(x)\} = \pi_x S.
    $$
By the definition of $w$ and Lemma \ref{lem:rho} again, we get   that
\begin{align*}
	\{x\in \T\ |\ w(x,0)=u_+(x)\} =&\, \Big\{ x\in (x_1,x_2)\ |\  \frac{F(x)}{\mathcal{T}} \in \mathbf{Z} \Big\} \bigcup \{x\in (\T \backslash(x_1,x_2)) \} \\
	=&\,\Big\{ x\in (x_1,x_2)\ |\  \frac{1}{\mathcal{T}}  \int_{x_0}^ x \frac{1}{-  u_+'(\tau) } \ d \tau \in \mathbf{Z} \Big\} \bigcup \{x\in (\T \backslash(x_1,x_2)) \}.
\end{align*}
On the other hand, for the projected curve $x(t):\R\to(x_1,x_2)$ on
$\T$ of an orbit contained in $\Sigma(P_2,P_1)$, 
we know that $$
	\dot x=\frac{\partial H}{\partial p}< 0.
	$$  
By the implicit function theorem, the inverse function of $x(t)$, denoted by  $t(x):(x_1,x_2)\to \R$, is well  defined.
Then we deduce that $x\in \pi_x\Phi^H_{k\mathcal{T}} (x_0,u_+'(x_0), u_+(x_0) )$ if and only if
\begin{equation}
k \mathcal{T}= t(x)-t(x_0)= \int_{x_0}^x t'(y) dy= \int_{x_0}^x\frac{1}{u'_+(y)}  dy.
\end{equation}
This implies that
$$
\pi_x S=\bigcup_{k\in \mathbf{Z}} \pi_x\Phi^H_{k\mathcal{T}} (x_0,u_+'(x_0), u_+(x_0) ) \bigcup \{x\in (\T \backslash(x_1,x_2))\}.
$$
Now the proof is complete.
\end{proof}

So far, we have verified that $S$ and $w$ satisfy all the assumptions stated in Theorem \ref{thm:1}. Then Main Result \ref{thm:2} is a direct consequence of Theorem \ref{thm:1}.

\section{Proof of Main Result \ref{thm:TC}}

Assume $\lambda<\lambda_1$. In this section we will show for any $\mathcal{T}>0$, there exists a subset  $\mathfrak{F}_\mathcal{T}\subset C(\mathbf{T},\R)$ such that $(\mathfrak{F}_\mathcal{T}, T^-_\mathcal{T})$ is  topologically conjugate to the symbolic dynamical system $(\Sigma_2,\sigma)$.

Recall the concept of topological conjugacy first.
 \begin{definition}[Topological conjugacy] 
 	Let $M$ and $N$ be metric spaces. Two $C^0$ maps $f: M \to M$ and $g: N \to N$ are said to be
 	topologically conjugate if there exists a homeomorphism $h: M \to N$ such that
 	\[
 	f = h^{-1} \circ g \circ h.
 	\]
 \end{definition}

\begin{proof}[Proof of  Main Result \ref{thm:TC}]
We divide the proof  into four steps.  
		
		\medskip
		
 \noindent \textbf{Step 1:}  We construct the map $h$ and the set  $\mathfrak{F}_\mathcal{T}$.
For  any given $\mathcal{T}>0$,  define  $h:\Sigma_2\to C(\T,\R)$  by 
\begin{equation}\label{eq:def-mathfrak-s-alpha}
\alpha\mapsto \mathfrak{s}_\alpha (x):=   \min\{  \varphi_{S_\alpha}(x), v(x)\},
\end{equation}
and let
$$ \mathfrak{F}_\mathcal{T}:= \{\mathfrak{s}_\alpha\ |\  \alpha \in \Sigma_2\},
$$
 where $S_\alpha$, $\varphi_{S_\alpha}$, $v(x)$ are defined as follows:
 \begin{itemize}
 	\item Definition of $S_\alpha$: for any fixed $x_0\in (x_1,x_2)$, set 
 	$$
 	X_0:=(x_0,u_+'(x_0),u_+(x_0))\in \Lambda_{u_+}, \quad X_i:=(x_i,u_+'(x_i),u_+(x_i))\in \Lambda_{u_+}, \, i=1,2.
 	$$
 	 Then for any $\alpha\in\Sigma_2$, define  a closed $ S_{\alpha}\subset\Lambda_{u_+}$ by
 \begin{equation}\label{eq:def-S-alpha}
 	 S_\alpha:=\{X_1,X_2 \} \cup  \Big(\bigcup_{s_{k}=1 }  \Phi^H_{ - k \mathcal{T}   }X_0\Big)   , \quad \alpha=(\cdots, s_{-2}, s_{-1}, s_0, s_1, s_2, \cdots) \in \Sigma_2. 
 \end{equation}
 \item Definition of $\varphi_{S}\in   C(\T,\R)$: by  Proposition \ref{prop:key-prop},  for any $S \subset \Lambda_{u_+}=N_{u_+}$, the following limit exists
$$
	 \varphi_{S}(\cdot ):= \lim_{\tau \to +\infty} \inf_{y\in \pi_x \Phi_{-\tau}^H S} h_{y,u_+(y)}(\cdot ,\tau)    \in C(\T,\R).
$$
	  \item Definition of $v(x)$: let  
	 \begin{align*}
	 	\Phi_{t}^H [x_0,x_2]:=\Phi_{t}^H \{(x,p,u)\in \Lambda_{u_+}\ \big|\ x\in [x_0,x_2] \cup [x_2,x_1]\},\\
	 		\Phi_{t}^H [x_1,x_0]:=\Phi_{t}^H \{(x,p,u)\in \Lambda_{u_+}\ \big|\  x\in [x_1,x_0] \cup [x_2,x_1]\}.
	 \end{align*}
Define
 \begin{equation}\label{eq:def-v(x)}
 	v(x):=\min \Big\{\lim_{t\to -\infty} \varphi_{\Phi_{t}^H [x_0,x_2]}(x), \lim_{t\to +\infty} \varphi_{\Phi_{t}^H [x_1,x_0]}(x) \Big\}.
 \end{equation}
Now we show that  $\displaystyle \lim_{t\to -\infty} \varphi_{\Phi_{t}^H [x_0,x_2]}(x)$ and $\displaystyle \lim_{t\to +\infty} \varphi_{\Phi_{t}^H [x_1,x_0]}(x) $ exist. 
Set $S=\Phi_{0}^H [x_0,x_2]$. Then for any $t_1<t_2\leqslant 0$,  $ X_2:=(x_2,u_+'(x_2),u_+(x_2)) \in \Phi^H_{t_1} S \subset  \Phi^H_{t_2} S$. Thus we have
\begin{equation}\label{eq:pf-Phi-t-decreasing}
\begin{split}
			 	\varphi_{\Phi_{t_2}^H S}(x)
				 =&\,  \lim_{\tau \to +\infty} \inf_{y\in \pi_x \Phi^H_{-\tau} \circ \Phi^H_{t_2}S} h_{y,u_+(y)}(x,\tau) \\
				 \leqslant &\,  \lim_{\tau \to +\infty} \inf_{y\in \pi_x \Phi^H_{-\tau} \circ \Phi^H_{t_1}S} h_{y,u_+(y)}(x,\tau) \\
				 =&\, \varphi_{\Phi_{t_1}^H S }(x)\\
				  \leqslant &\, \varphi_{ X_2 }(x).
\end{split}
		\end{equation}
 This implies that $\varphi_{ \Phi_{t}^H S}(x)$ is decreasing in $t<0$ and bounded from above by $\|\varphi_{ X_2 }\|_\infty$. Then the limit $\displaystyle \lim_{t\to -\infty} \varphi_{\Phi_{t}^H [x_0,x_2]}(x)$ exists.The existence of the other limit follows by a similar argument.
\end{itemize}

\bigskip

  \noindent \textbf{Step 2:} We show that $ T_\mathcal{T}^- \circ h=h\circ \sigma$, that is,
  \begin{align}\label{7-7}
  T_{\mathcal{T}}^- \mathfrak{s}_\alpha= \mathfrak{s}_{\sigma( \alpha)},  \quad \forall \alpha\in \Sigma_2.
  \end{align}
  Note that by   Proposition \ref{pr-sg} (6), we have for any $\alpha\in \Sigma_2$,
\begin{equation}\label{eq:pf-thm5-step2-1}
	T_{\mathcal{T}}^- \mathfrak{s}_\alpha(x)= T_{\mathcal{T}}^- \min\{  \varphi_{S_\alpha}(x), v(x)\}=\min\{  T_{\mathcal{T}}^- \varphi_{S_\alpha}(x), T_{\mathcal{T}}^- v(x)\}.
\end{equation}
In order to prove \eqref{7-7}, we only need to show the following two things.

(i) $T_{\mathcal{T}}^- \varphi_{S_\alpha}(x)=\varphi_{S_{\sigma(\alpha)} }(x)$ for all $\alpha\in \Sigma_2$. In fact, by the definition of $S_\alpha$, we have that for any $\alpha=(\cdots, s_{-2}, s_{-1}, s_0, s_1, s_2, \cdots) \in \Sigma_2$,
  	\begin{align*}
  		 \Phi_{\mathcal{T}}^H S_\alpha =&\,  \Phi_{\mathcal{T}}^H \Big( \{X_1,X_2 \} \cup  \bigcup_{s_{k}=1 } \Phi^H_{ -k \mathcal{T} }X_0 \Big) \\
  		  =&\,  \{X_1,X_2 \} \cup  \bigcup_{s_{k}=1 }{ \Phi^H_{ -(k-1) \mathcal{T}  } } X_0  ={   \{X_1,X_2 \} \cup \bigcup_{s_{j+1}=1 } \Phi^H_{ -j\mathcal{T} } X_0  }  =S_{\sigma (\alpha)}.
  	\end{align*}
Applying Proposition \ref{prop:key-prop},  we get that for any $x\in \T$,
 $$
  T_{\mathcal{T}}^- \varphi_{S_\alpha}(x)=\varphi_{\Phi_{\mathcal{T}}^H S_\alpha}(x) =\varphi_{S_{\sigma(\alpha)} }(x) . 
  $$

(ii) $v(x)$ is a viscosity solution of \eqref{0-3}, i.e., $T_t^-v(x)=v(x)$ for any $t\geqslant0$. In fact, due to the arguments in Step 1, the following function
\begin{equation}\label{eq:pf-LY-step3-u1}
 u_1(x):=\lim_{t\to -\infty} \varphi_{\Phi_{t}^H [x_0,x_2]}(x)
\end{equation}
 is well defined.
Firstly, we show that $\{ \varphi_{\Phi_{t}^H [x_0,x_2]}(x) \}_{t<1} $ is equi-Lipschitz. By Proposition \ref{prop:key-prop} (2), for any $x$, $y\in\T$ we get that 
\begin{align*}
\Big| \varphi_{\Phi_{t}^H [x_0,x_2]}(x)  -  \varphi_{\Phi_{t}^H [x_0,x_2]}(y)  \Big| =&\,  \Big|  T_{1}^- \varphi_{\Phi_{t-1}^H [x_0,x_2]}(x)  - T_{1}^- \varphi_{\Phi_{t-1}^H [x_0,x_2]}(y) \Big|\\
= &\,\Big|  \inf_{z\in \T} h_{z, \varphi_{\Phi_{t-1}^H [x_0,x_2]}(z)}(x,1)    - \inf_{z\in \T} h_{z, \varphi_{\Phi_{t-1}^H [x_0,x_2]}(z)}(y,1)   \Big| \\
\leqslant &\, \sup_{z\in \T} \Big|  h_{z, \varphi_{\Phi_{t-1}^H [x_0,x_2]}(z)}(x,1)  -h_{z, \varphi_{\Phi_{t-1}^H [x_0,x_2]}(z)}(y,1)   \Big|.
\end{align*}
By \eqref{eq:pf-Phi-t-decreasing}, we have
$$
 \varphi_{\Phi_{0}^H[x_0,x_2]} (x) \leqslant\varphi_{  \Phi_{t}^H [x_0,x_2]}(x) \leqslant \varphi_{X_2}(x), \quad t\leqslant 0.
$$
 Notice that $h_{\cdot,\cdot}(\cdot,1)$ is Lipschitz on $\T \times [\min_{x\in \T} \varphi_{\Phi_{0}^H[x_0,x_2]} (x)  , \max_{x\in \T} \varphi_{X_2}(x) ]\times \T$ with Lipschitz constant $\kappa_1>0$, and thus we get  that $|  \varphi_{\Phi_{t}^H [x_0,x_2]}(x)  -  \varphi_{\Phi_{t}^H [x_0,x_2]}(y) | \leqslant \kappa_1 d(x,y)$ for any $t<1$. 
Then the limit in \eqref{eq:pf-LY-step3-u1} is  uniform.
Note that by Proposition \ref{prop:key-prop}, for any $s>0$, we get that
 \begin{align*}
 	T^-_s u_1(x)=T^-_s \lim_{t\to -\infty} \varphi_{\Phi_{t}^H [x_0,x_2]}(x) =\lim_{t\to -\infty} T^-_s \varphi_{\Phi_{t}^H [x_0,x_2]}(x)
 	 = \lim_{t\to -\infty}\varphi_{\Phi_{t+s}^H [x_0,x_2]}(x)= u_1(x).
 \end{align*}
 Thus, $u_1(x)$ is a viscosity solution of \eqref{0-3}.  By quite similar arguments one can deduce that the limit
\begin{equation}\label{eq:pf-LY-step3-u2}
 u_2(x):= \lim_{t\to +\infty} \varphi_{\Phi_{t}^H [x_1,x_0]}(x),
\end{equation}
  exists and is also a viscosity solution of \eqref{0-3}. Hence, by   Proposition \ref{pr-sg} (6),  we obtain that
\begin{align*}
	T_s^- v(x)=&\,  T_s^- \min \{ u_1(x),u_2(x) \}=  \min \{ T_s^-u_1(x),T_s^-u_2(x) \} 
	\\
	=&\,  \min \{ u_1(x),u_2(x) \}=v(x)
\end{align*}
for any $s>0$. Thus $v(x)$ is a viscosity solution of \eqref{0-3}.

  Combining (i), (ii) with   \eqref{eq:pf-thm5-step2-1}, we get that for any $\alpha\in \Sigma_2$ and any $x\in \T$,
  $$
  T_{\mathcal{T}}^- \mathfrak{s}_\alpha(x)=\min\{  T_{\mathcal{T}}^- \varphi_{S_\alpha}(x), T_{\mathcal{T}}^- v(x)\}=\min \{\varphi_{S_{\sigma(\alpha)} }(x),v(x) \}= \mathfrak{s}_{\sigma(\alpha)}(x).
  $$

\medskip

  \noindent \textbf{Step 3:} We prove that $T_{\mathcal{T}}^-: \mathfrak{F}_\mathcal{T} \to \mathfrak{F}_\mathcal{T} $ is a continuous self-mapping. By Proposition \ref{pr-sg} (3) $T_{t}^-$  is $e^{|\lambda| t}$- expansiveness, i.e., $\| T_t^{-} \varphi- T_t^{-}\psi \|_\infty \leqslant e^{|\lambda| t} \cdot\| \varphi-\psi \|_\infty$ for any $\varphi,\psi\in C(\T,\R), t>0$. Then $T_{\mathcal{T}}^-$ is continuous. Note that $T_{\mathcal{T}}^- \mathfrak{s}_\alpha= \mathfrak{s}_{\sigma(\alpha)}$ and $\sigma(\alpha)\in  \Sigma_2$. Then $\mathfrak{s}_{\sigma(\alpha)}\in  \mathfrak{F}_\mathcal{T} $.

\medskip
  \noindent \textbf{Step 4:}  We show that $h:\Sigma_2\to \mathfrak{F}_\mathcal{T}$ is a homeomorphism and $\mathfrak{F}_\mathcal{T}$ is compact. Recall $h(\alpha)=\mathfrak{s}_\alpha=\min \{ \varphi_{S_\alpha}(x), v(x)\}$. We state a lemma here, whose proof will be given later.
\begin{lemma}\label{lem:pf-thm5-step4-main}\ 
\begin{itemize}
	\item[(1)] Let $S \subset N_{u_+}$   be closed. Then 
$\varphi_S\geqslant u_+$ and	$$
	\Big \{x\in (x_1,x_2)\ |\ \varphi_S(x) = u_+(x) \Big \}= \pi_xS\cap (x_1,x_2).
	    $$
	\item[(2)] For any $x\in (x_1,x_2)$, there holds $v(x)=\min \{u_1(x),u_2(x)\}  >u_+(x).$
\end{itemize}
\end{lemma}

The proof that $h$ is a homeomorphism is split into three parts.
\medskip
 
\noindent \textbf{Part 1:} $h$ is a bijection. By definition, $h$ is surjective. It remains to show that $h$ is injective. For any different $\alpha$, $\beta\in \Sigma_2 $,  there exists $i\in \mathbf{Z}$ with $0=\alpha_i\neq \beta_i=1$. By  Lemma \ref{lem:pf-thm5-step4-main} (1) and  $\Phi_{-i\mathcal{T}}^H X_0\in  S_\beta,$  $\Phi_{-i\mathcal{T}}^H X_0\notin  S_\alpha$,     there hold 
$$
 \varphi_{S_\beta }( y_i )=u_+(  y_i) , \quad \text{and} \quad  \varphi_{S_\alpha }( y_i ) > u_+( y_i  ), \quad y_i:=\pi_x\Phi_{-i\mathcal{T}}^H X_0.
 $$
   Applying  Lemma \ref{lem:pf-thm5-step4-main} (2) , $v( y_i )> u_+( y_i  )$. Then we have
\begin{align*}
	\|\mathfrak{s}_\alpha-\mathfrak{s}_\beta  \|_\infty=&\,\Big\|  \min\{  \varphi_{S_\alpha}(x), v(x)\} -   \min\{  \varphi_{S_\beta} (x) , v(x)\}\Big\|_\infty \\
	\geqslant &\, \Big|   \min\{  \varphi_{S_\alpha}( y_i ), v( y_i)\} -   \min\{  \varphi_{S_\beta}( y_i )  , v( y_i )\}\Big|\\
= &\, \Big| \min \{ \varphi_{S_\alpha }( y_i ), v( y_i ) \}-u_+( y_i  ) \Big| \\
	= &\,  \min \{ \varphi_{S_\alpha }( y_i ), v( y_i ) \}-u_+( y_i  ).
\end{align*}
Let $\alpha^i:=(\cdots 1,1,0,1,1 \cdots  )\in \Sigma_2$ with $(\alpha^i)_i=0$,  $(\alpha^i)_j=1$, $j\neq i$. Then $S_\alpha \subset S_{\alpha^i}$ implies that 
\begin{equation}\label{eq:thm5-bijection+mi}
\begin{split}
	\|\mathfrak{s}_\alpha-\mathfrak{s}_\beta  \|_\infty \geqslant &\,  \min \{ \varphi_{S_\alpha }( y_i ), v( y_i ) \}-u_+( y_i  )  \\
	\geqslant &\,   \min \{ \varphi_{S_{\alpha^i}}( y_i ), v( y_i ) \}-u_+(  y_i )\\
	=: &\, M_i >0.
\end{split}
\end{equation}
Here $M_i$ depends upon  $X_0$ and $i$,  yet is independent of  $\alpha$ and $\beta$.
Hence,  $h: \Sigma_2\to \mathfrak{F}_\mathcal{T}, \alpha\mapsto  \mathfrak{s}_\alpha$ is a bijection. Notice that  $\Sigma_2$ is a uncountable set implies that the set $\mathfrak{F}_\mathcal{T}$ also is uncountable. 

\medskip
\noindent \textbf{Part 2:} The map $h$ is continuous, i.e.,  for any $\alpha  \in \Sigma_2$ and $\epsilon>0$, there exists $\delta>0$ such that for any $\beta\in  \Sigma_2$ satisfying $d(\alpha,\beta)<\delta$,  there holds $\|\mathfrak{s}_\alpha-  \mathfrak{s}_\beta \|_\infty\leqslant \epsilon$.
Firstly, we prove that for any $\alpha\in \Sigma_2$, 
\begin{equation}\label{eq:pf-thm5-s-(-m,m)-limit}
	\lim_{m\to +\infty} \|\mathfrak{s}_{\alpha_{(-m,m)}} - \mathfrak{s}_{\underline \alpha_{(-m,m)}} \|_\infty
	=0,
\end{equation}
where  
\begin{align*}
	\alpha_{(-m,m)}:= &\,( \cdots0, 0, \alpha_{-m}, \alpha_{-m+1},\cdots,\alpha_{m-1}, \alpha_{m},0,0 \cdots ),\\
\underline \alpha_{(-m,m)}:=&\, ( \cdots 1, 1, \alpha_{-m}, \alpha_{-m+1},\cdots,\alpha_{m-1}, \alpha_{m},1,1 \cdots ).
\end{align*}
 Then by  \eqref{eq:def-mathfrak-s-alpha} we have 
$$
\mathfrak{s}_{\underline \alpha_{(-m,m)}}  \leqslant  \mathfrak{s}_\alpha \leqslant \mathfrak{s}_{\alpha_{(-m,m)}}.
$$
Note that for any $m\in \mathbf{N}$,  set $\hat\alpha_{(-m,m)}:= ( \cdots1, 1, 0, 0,\cdots,0, 0,1,1 \cdots ) $ with $ (\hat\alpha_{(-m,m)})_i=0$ for any $i\in [-m,m]$. Then  we have
\begin{equation}\label{eq:pf-thm5-s-alpha-(-m,m)}
\begin{split}
	&\,\|\mathfrak{s}_{\alpha_{(-m,m)}} - \mathfrak{s}_{\underline \alpha_{(-m,m)}}\|_\infty\\
	 =&\, \Big\| \min \{ \varphi_{S_{\alpha_{(-m,m)}}}(x),  v(x)\} - \min \{ \varphi_{S_{\underline \alpha_{(-m,m)}}}(x),  v(x)\}  \Big\|_\infty \\
= &\,\Big\| \min \{ \varphi_{S_{\alpha_{(-m,m)}}}(x),  v(x)\} - \min \{ \varphi_{S_{ \alpha_{(-m,m)}}}(x),  \varphi_{S_{\hat \alpha_{(-m,m)}}}(x),  v(x)\}  \Big\|_\infty \\
\leqslant &\, \Big\|\min\{ \varphi_{S_{\hat \alpha_{(-m,m)}}}(x),v(x)\}- v(x) \Big\|_\infty ,
\end{split}
\end{equation}
where the last inequality is due to the basic inequality \begin{align*}
|\min\{a,c\}-\min\{a,b,c\}| 
=&\, \min\{a,c\}-\min\{\min\{a,c\},\,b\} \\
=&\, \max\{\min\{a,c\}-b,\;0\} \\
\leqslant &\,    \max\{c-b,\;0\}= c-\min\{b,c\}=|\min\{b,c\}-c| .
\end{align*}
 Let
\begin{align*}
	\hat\alpha^+_{(-m,m)}:=&\, ( \cdots 0, 0, 0, 0,\dots,0, 0,1,1 \cdots ), \quad    (\hat\alpha_{(-m,m)})_i=1, \quad i> m,\\
	\hat\alpha^-_{(-m,m)}:=&\, ( \cdots 1, 1, 0, 0,\dots,0, 0, 0,0 \cdots ), \quad    (\hat\alpha_{(-m,m)})_i=1, \quad i<-m.
\end{align*}
By  \eqref{eq:def-S-alpha}, one obtains that 
$$
 S_{	\hat\alpha^+_{(-m,m)}} \subset   \Phi_{-m\mathcal{T}}^H[x_0,x_2],  \quad S_{	\hat\alpha^-_{(-m,m)}} \subset  \Phi_{m\mathcal{T}}^H  [x_1,x_0],
$$
which yields that for any $x\in \T$,
$$
\varphi_{S_{\hat \alpha^+_{(-m,m)}}}(x) \geqslant \varphi_{ \Phi_{-m\mathcal{T}}^H[x_0,x_2]}(x), \quad \varphi_{S_{\hat \alpha^-_{(-m,m)}}}(x) \geqslant \varphi_{\Phi_{m\mathcal{T}}^H [x_1,x_0] }(x).
$$
Thus,  in view of  \eqref{eq:pf-thm5-s-alpha-(-m,m)}, we get that
 \begin{align*}
 	&\,\|\mathfrak{s}_{\alpha_{(-m,m)}} - \mathfrak{s}_{\underline \alpha_{(-m,m)}}\|_\infty 
 	 \leqslant   \Big\|\min\{ \varphi_{S_{\hat \alpha_{(-m,m)}}}(x),v(x)\}- v(x) \Big\|_\infty  \\
 	 =&\,\Big\|\min\{ \varphi_{S_{\hat \alpha^+_{(-m,m)}}}(x),\varphi_{S_{\hat \alpha^-_{(-m,m)}}}(x),v(x)\}- v(x) \Big\|_\infty \\
 	 \leqslant &\,  \| \min\{  \varphi_{\Phi_{-m\mathcal{T}}^H[x_0,x_2]},\varphi_{\Phi_{m\mathcal{T}}^H   [x_1,x_0]},v(x)\}-v(x) \|_\infty. 
 \end{align*}
Recall the definition of $v(x)$, i.e.,
  $$
	  v(x)=\min \Big\{\lim_{t\to -\infty} \varphi_{\Phi_{t}^H [x_0,x_2]}(x), \lim_{t\to +\infty} \varphi_{\Phi_{t}^H [x_1,x_0]}(x) \Big\}.
$$
Then $ \displaystyle \lim_{m\to +\infty} \| \min\{  \varphi_{\Phi_{m\mathcal{T}}^H [x_1,x_0]}, \varphi_{\Phi_{-m\mathcal{T}}^H[x_0,x_2]},v(x)\}-v(x) \|_\infty =0$ 
 by the uniform convergence established in Step 2. Hence, we have proven that $$\displaystyle \lim_{m\to +\infty} \| \mathfrak{s}_{\alpha_{(-m,m)}} - \mathfrak{s}_{\underline \alpha_{(-m,m)}} \|_\infty=0.$$

Now, we prove that $h$ is continuous. For any $\alpha  \in \Sigma_2$ and $\epsilon>0$, by \eqref{eq:pf-thm5-s-(-m,m)-limit},   there exists $m_\epsilon\in \mathbf{N}$ such that 
$$
\| \mathfrak{s}_{\alpha_{(-m,m)}} - \mathfrak{s}_{\underline \alpha_{(-m,m)}} \|_\infty\leqslant \epsilon , \quad \forall m\geqslant m_\epsilon.
$$
By the definition of $d(\cdot, \cdot)$ on  $\Sigma_2$, there exists $\delta>0$ such that for any $\alpha,\beta \in \Sigma_2$ satisfying $d(\alpha,\beta)<\delta$, there holds that
$$
\alpha_i=\beta_i, \quad \forall \, |i|\leqslant m_\epsilon.
$$
Note that, by  \eqref{eq:def-S-alpha},   $ \mathfrak{s}_{\underline \alpha_{(-m_\epsilon,m_\epsilon)}}   \leqslant \mathfrak{s}_\alpha  \leqslant \mathfrak{s}_{\alpha_{(-m_\epsilon,m_\epsilon)}} $ and $ \mathfrak{s}_{\underline \alpha_{(-m_\epsilon,m_\epsilon)}}   \leqslant  \mathfrak{s}_\beta  \leqslant \mathfrak{s}_{\alpha_{(-m_\epsilon,m_\epsilon)}} $. Then we have
$$
\|\mathfrak{s}_\alpha-  \mathfrak{s}_\beta \|_\infty   \leqslant \| \mathfrak{s}_{\alpha_{(-m_\epsilon,m_\epsilon)}} - \mathfrak{s}_{\underline \alpha_{(-m_\epsilon,m_\epsilon)}} \|_\infty\leqslant \epsilon.
$$
We conclude that $h$ is continuous.

Since $\Sigma_2$ is compact and $h:\Sigma_2\to C(\T,\R)$ is
continuous, its image $\mathfrak F_{\mathcal T}=h(\Sigma_2)$
is compact in $C(\T,\R)$. Since $\Sigma_2$ is compact and $\mathfrak{F}_{\mathcal{T}}$ is a Hausdorff space with $\|\cdot \|_\infty$, by Step 1 and 2, $h:\Sigma_2\to  \mathfrak{F}_{\mathcal{T}}$ is a continuous bijection. Notice that continuous bijection from a compact space to a Hausdorff space is a homeomorphism \cite[Theorem 26.6]{Munkres}. Hence $h$  is a homeomorphism.
 
\medskip
%

So far we have proved that the map $h:\Sigma_2\to \mathfrak{F}_\mathcal{T}$ is a homeomorphism. And thus the proof of Main Result \ref{thm:TC} is complete.
\end{proof}

The final task of this paper is to prove Lemma  \ref{lem:pf-thm5-step4-main}.
  
\begin{proof}[Proof of Lemma \ref{lem:pf-thm5-step4-main}] 
We split the proof into six steps. Steps 1-5 serve to establish the first conclusion of the lemma. Step 1 shows some properties of $\varphi_S$, and  Steps 2-4 address the case $\pi_x S\cap (x_1,x_2)\neq \emptyset$, while Step 5 treats the case $\pi_x S\cap (x_1,x_2)= \emptyset$. In Step 6 we prove item (2) in the lemma. 

\medskip
 \noindent \textbf{Step 1:} We show that 
  \begin{equation}\label{eq:prop-varphi-S}
 \varphi_S\geqslant u_+, \quad \text{and} \quad	\pi_xS\subset \{x\in \T\ |\ \varphi_S(x)=u_+(x) \}.
  \end{equation}
   Firstly, from
			  $$
	 \inf_{y\in  \pi_x \Phi^H_{-t} S} h_{y,u_+(y)}(x,t)   \geqslant  \inf_{y\in  \T } h_{y,u_+(y)}(x,t)=T_t^- u_+(x)\geqslant u_+(x), 
	    $$
	    we get that
	    $$
	      \varphi_S(x)= \lim_{t\to +\infty} \inf_{y\in  \pi_x \Phi^H_{-t} S} h_{y,u_+(y)}(x,t) \geqslant u_+(x).
$$
Next, for any $ Z:=(x,u_+'(x),u_+(x)) \in S$, set $Z(-\tau):=(x(-\tau), u_+'(x(-\tau)), u_+(x(-\tau)))= \Phi_{-\tau}^H  Z$.  Then by \eqref{eq:pf-step2-0},
	  $$
	 \inf_{y\in  \pi_x \Phi^H_{-t} S} h_{y,u_+(y)}(x,t)   \leqslant    h_{x(-t),u_+(x(-t))}(x,t)  = u_+(x).
	    $$
Thus 
$$
 u_+(x)\leqslant  \varphi_S(x)= \lim_{t\to +\infty} \inf_{y\in  \pi_x \Phi^H_{-t} S} h_{y,u_+(y)}(x,t) \leqslant u_+(x), \quad \forall x\in \pi_xS,
$$
which implies that $\pi_x S\subset \{x\in M: \varphi_S(x)=u_+(x)\}$.
\medskip 

\noindent \textbf{Step 2:}
For any  $S \subset \Lambda_{u_+} $   satisfying $\pi_x S\cap (x_1,x_2)\neq \emptyset$, we firstly  construct that 
	\begin{equation}\label{eq:def-W-S}
	w_S(x,t):=\inf\limits_{z\in   \pi_xS\cap(x_1,x_2)} w_z(x,t), \quad w_z(x,t):=\begin{cases}
		u_+ +   \epsilon \rho(x) \cdot \eta (F(z,x)+t) , \quad  & x\in [x_1,x_2],\\
		u_+, \quad & x\in \mathbf{T} \backslash [x_1,x_2],
	\end{cases} 
	\end{equation}
	 where $\epsilon>0$ and  $\rho(x)$ is defined in \eqref{eq:def-rho(x)} by
	 $$
	 \rho(x) :=\, \begin{cases}
  -\frac{\lambda }{4    }(x-x_1)^2- \frac{V(x_1) }{\lambda}	-u_+, \quad &x\in[x_1,x^*], \\
  -\frac{\lambda }{4    }(x-x_2)^2 -\frac{V(x_2) }{\lambda}-u_+, \quad & x\in[x^* ,x_2], \\
	   0, \quad & x\in \mathbb{T}\backslash [x_1,x_2],
\end{cases} 
	 $$
	 and for any $z\in (x_1,x_2)$,
\begin{equation}\label{eq:def-F(z,x)-}
	F(z,x):=\int_{z}^ x \frac{1}{-  u_+'(\tau) } \ d \tau ,\quad \forall x\in (x_1, x_2), \quad 
\eta(\tau) := \begin{cases} \mathrm{e}^{-\frac{1}{\tau
^2}}, & \tau \in \R\backslash\{0\},  \\ 0, & \tau = 0.\end{cases}
\end{equation}
	  \medskip 

\noindent \textbf{Step 3:} Let $M_0(\lambda)$ be as in Lemma \ref{eq:lem-M0(lambda)}.  We show that for
$$
0<\epsilon \leqslant \min\Big\{  \frac{-2\lambda}{M_0(\lambda )\cdot( \lambda^2-4\lambda+432 e^{-3} )}, \frac{\lambda^2}{2( \lambda^2-4\lambda+432 e^{-3} )} \Big\},
$$
  $w_S(x,t)$ is 
 a viscosity subsolution  of \eqref{DHJ}.
Note that $\eta(0)=0$, $ \eta(\R\backslash \{0 \} )\in (0,1) $ and $\displaystyle \lim_{x\to 0} \frac{(\eta'(x))^2}{\eta(x)} =\lim_{x\to 0} 4x^{-6} e^{-\frac{1}{x^2}}=0$ and
$$
|\eta'(x)|< 1, \quad \frac{(\eta'(x))^2}{\eta(x)} \leqslant 108e^{-3} ,\quad \forall x\in \R.
$$
For any fixed $z\in (x_1,x_2)$ and for any $ x\in (x_1,x_* ) \cup ( x_*, x_2) $, one gets that
    	\begin{align*}
	\partial_t w_z(x,t) =&\,  \epsilon \rho(x) \cdot  \eta'(F(z,x)+t),   \\
	\partial_x w_z(x,t) =&\,  u_+'(x)+ \epsilon \rho(x) \eta'(F(z,x)+t )\cdot  F'(z,x)    + \epsilon \rho^{\prime }(x)  \eta(F(z,x)+t) .  
\end{align*}
This implies that for any $x\in (x_1,x_* ) \cup ( x_*, x_2) $, we have 
\begin{align*}
 \mathcal{F}_z(x,t):=&\, \partial_t w_z(x,t) + \frac{1}{2} (\partial_x w_z(x,t) )^2+V(x) + \lambda  w_z(x,t)   \\
 =&\,  \frac{1}{2} ( \partial_x w_z(x,t)-  u_+'(x))^2 +  \epsilon (\lambda \rho(x) +u_+'(x)\rho^{\prime }(x)) \cdot \eta(F(z,x)+t).
 \end{align*}
Moreover, in view of 
\begin{align*}
	 &\, \frac{1}{2} ( \partial_x w_z(x,t)-  u_+'(x))^2 \\
	 = &\, \frac{1}{2}\Big( \epsilon \rho(x) \eta'(F(z,x)+t )\cdot  \frac{-1}{u_+'(x)}   + \epsilon \rho^{\prime }(x)  \eta(F(z,x)+t) \Big)^2 \\
	 \leqslant &\, \frac{\epsilon^2}{2}  \Big(  \frac{ \rho(x)^2}{u_+'(x)^2}\frac{(\eta'(F(z,x)+t))^2}{\eta(F(z,x)+t)}   + \frac{2\rho(x) |\rho'(x)| }{|u_+'(x)|} |\eta'(F(z,x)+t )| + \rho'(x)^2  \Big)  \cdot \eta(F(z,x)+t)  \\
	 \leqslant &\,   \epsilon^2  \Big(  \frac{   \rho(x)^2 }{u_+'(x)^2}  \frac{108}{e^3} + \frac{2\rho(x) |\rho'(x)| }{|u_+'(x)|}  + \rho'(x)^2  \Big) \cdot \eta(F(z,x)+t), 
\end{align*} 
we obtain that
\begin{align*}
&\,\mathcal{F}_z(x,t)
 = \partial_t w_z(x,t) + \frac{1}{2} (\partial_x w_z(x,t) )^2+V(x)+ \lambda  w_z(x,t) \\
\leqslant &\,\epsilon \cdot  \eta(F(z,x)+t)  \cdot \Bigg( \Big( \frac{   \rho^2(x) }{(u_+'(x))^2}  \frac{108}{e^3} + \frac{2\rho(x) |\rho'(x)| }{|u_+'(x)|}  + (\rho'(x))^2 \Big)\cdot \epsilon + \lambda \rho(x) +u_+'(x) \rho^{\prime }(x)\Bigg).
\end{align*}
The remaining part of the proof is nearly the same as Step 2 in the proof of Lemma \ref{lem:thm2-mainlem}. Let 
$$
0<\epsilon \leqslant \min\Big\{  \frac{-2\lambda}{M_0(\lambda )\cdot( \lambda^2-4\lambda+432 e^{-3} )}, \frac{\lambda^2}{2( \lambda^2-4\lambda+432 e^{-3} )} \Big\}.
$$
 For any fixed $x\in  (x_1,x_2)$, if there holds $|u_+'(x) \cdot  \rho^{\prime }(x)| \leqslant -\frac{1}{2}\lambda \rho(x)$
	then
 \begin{align*}
		\mathcal{F}_z(x,t)\leqslant &\, \epsilon \eta(F(z,x)+t) \cdot \Bigg(\Big( 108e^{-3} - \lambda +\frac{1}{4}\lambda^2  \Big) \frac{ \rho(x)^2 }{u_+'(x)^2}   \cdot \epsilon +\frac{1}{2} \lambda \rho(x) \Bigg)\\
		\leqslant &\, \epsilon   \eta(F(z,x)+t)\cdot   \rho(x) \cdot \Bigg(\Big( 108e^{-3} - \lambda +\frac{1}{4}\lambda^2  \Big)  M_0 \cdot \epsilon +\frac{1}{2} \lambda  \Bigg)\\
		\leqslant &\, 0.
	\end{align*}
	If $|u_+'(x) \cdot  \rho^{\prime }(x)| > -\frac{1}{2}\lambda \rho(x)$, then by Lemma \ref{eq:ma2-pf-subsolution}, we have
	   \begin{align*}
		\mathcal{F}_z(x,t) \leqslant &\, \epsilon \eta(F(z,x)+t) \cdot \Bigg(\Big(  1-  \frac{4}{\lambda}+ \frac{432}{e^3 \lambda^2 }  \Big) \rho'(x)^2  \cdot \epsilon-\frac{1}{2} \rho'(x)^2 \Bigg) \\
		= &\,  \epsilon \eta(F(z,x)+t) \cdot \Bigg(\Big(  1-  \frac{4}{\lambda}+ \frac{432}{e^3 \lambda^2 }  \Big)   \cdot \epsilon-\frac{1}{2} \Bigg)\rho'(x)^2  \\
		\leqslant &\, 0.
	\end{align*}
 Thus $w_{z}(x,t)$ is an almost everywhere  subsolution of \eqref{DHJ} for any $z\in (x_1,x_2)$. In view of the convexity of $H(x,p,u)$ in $p$, we get that $w_{z}(x,t)$ is a viscosity subsolution of \eqref{DHJ}  for any $z\in (x_1,x_2)$. By \cite[Proposition 2.1]{DFIZ} and  the equi-Lipschitz property of $w_{z}(x,t)$ for $z\in (x_1,x_2)$, we obtain that
$$
w_S(x,t)=\inf_{z\in  \pi_x S\cap(x_1,x_2)}w_{z}(x,t)
$$
 is also a  viscosity subsolution of \eqref{DHJ}.

  \medskip 

 \noindent \textbf{Step 4:} We show that 	$$
	\Big \{x\in (x_1,x_2)\ |\ \varphi_S(x) = u_+(x) \Big \}=\pi_x S\cap (x_1,x_2).
	    $$
Note that $\rho(\cdot)$ and $\eta(\cdot)$ are non-negative functions. Then by the definition of $w_S(x ,0)$, we have $w_S(x,0)\geqslant u_+(x)$. Next, in view of the comparison principle for \eqref{DHJ}, we have that 
 $T_t^- w_S(x,0) \geqslant w_S(x,t) $ for any $(x,t)\in \T \times (0,+\infty)$, since $T_t^- w_S(x,0)$ is a viscosity solution of \eqref{DHJ} and $w_S(x,t) $ is a viscosity subsolution of \eqref{DHJ}. Since
 $w_S(y,0)=u_+(y)$ for any $y\in \pi_x S$, we deduce that for any $(x,t)\in \T \times (0,+\infty)$,
\begin{equation}\label{eq:thm-5-(5.2)}
	 \inf_{y\in \pi_x S} h_{y,u_+(y)}(x,t) = \inf_{y\in \pi_x S} h_{y,w_S(y,0)}(x,t)  \geqslant  \inf_{y\in \T} h_{y,w_S(y,0)}(x,t)  = T_t^- w_S(x,0) \geqslant  w_S(x,t).
\end{equation}
For any $z\in(x_1,x_2)$, set $z(-\tau):=\pi_x \Phi_{-\tau}^H (z,u_+'(z),u_+(z))$. Note that for $\tau\geqslant 0$,
$$
F(z(-\tau),x) = \int_{z(-\tau)}^x \frac{1}{-u_+'(y)}dy =- \int_{z(-\tau)}^x t'(y)dy= t(z(-\tau))-t(x),
$$
  where $t=t(x)$ denotes the time parametrization of the orbit and thus $t'(x)=\frac{1}{u_+'(x)}$.
Then we get that 
$$
F(z,x)=   t(z)-t(x)= t(z(-\tau))+\tau-t(x)= F(z(-\tau),x)+\tau.
$$
For any $x\in (x_1,x_2)$, by the definition of $w_z(x,t)$, we deduce that for any $\tau\geqslant 0$,
\begin{align*}
	w_z(x,0)=&\, u_+(x) +  \epsilon \rho(x) \cdot \eta (F(z,x)),\\
	w_{z(-\tau)}(x,\tau)=&\,u_+(x) +  \epsilon \rho(x) \cdot \eta (F(z(-\tau),x)+\tau).
\end{align*}
This implies that for any $x\in (x_1,x_2)$,
\begin{equation}\label{eq:pf-lem5.2-w_S(x,0)}
\begin{split}
	 w_S(x,0)=&\,\inf_{z\in   \pi_x S\cap(x_1,x_2)} w_z(x,0)=\inf_{z\in  \pi_x S\cap(x_1,x_2)} w_{z(-\tau)}(x,\tau)\\
	 =&\, \inf_{z\in \pi_x  \Phi_{-\tau}^H S\cap(x_1,x_2)} w_{z}(x,\tau)= w_{  \Phi_{-\tau}^H S}(x,\tau ).
\end{split}
\end{equation}
Substituting $\Phi_{-\tau }^H S$ for $S$ in  \eqref{eq:thm-5-(5.2)} and \eqref{eq:pf-lem5.2-w_S(x,0)}, we have that 
	 	 $$
	\displaystyle  \inf_{y\in \pi_x \Phi_{-\tau }^H S} h_{y,u_+(y)}(x,\tau ) \geqslant w_{  \Phi_{-\tau}^H S}(x,\tau )=w_S(x,0), \quad \forall\tau \geqslant 0.
	$$ 
	This shows that for any $x\in (x_1,x_2)$,
	 \begin{equation}\label{eq:thm-5-(5.3)}
	  \varphi_S(x)= \lim_{t\to +\infty} \inf_{y\in  \pi_x \Phi^H_{-t} S} h_{y,u_+(y)}(x,t) \geqslant w_S(x,0).
	 \end{equation}
 Since $S$ is closed, then by the definition of $w_S(x,0)$, we have
	  \begin{equation}\label{eq:thm-5-(5.3)-1}
	\Big \{x\in (x_1,x_2)\ |\ w_S(x,0) = u_+(x) \Big \}=\pi_x S \cap (x_1,x_2).
\end{equation}
 Due to \eqref{eq:prop-varphi-S}, we deduce that  $\pi_x S\cap (x_1,x_2)\subset \{x\in (x_1,x_2)\, |\, \varphi_S(x) = u_+(x) \}$.
	Combining \eqref{eq:thm-5-(5.3)} and \eqref{eq:thm-5-(5.3)-1},  we get that  
		\begin{equation}\label{eq:thm1.4-pf-varphi_s=s}
	\Big \{x\in (x_1,x_2)\ |\ \varphi_S(x) = u_+(x) \Big \}=\pi_x S\cap (x_1,x_2).
		\end{equation}

	 \medskip 

 \noindent \textbf{Step 5:} 
	   Here, we focus on the case that $S\subset N_{u_+}$ satisfying $\pi_x S\cap (x_1,x_2)=\emptyset$. Define  $w_0(x)$ by 
\begin{align*}
w_0(x):=\begin{cases}
		u_+(x) +    \rho(x), \quad  & x\in [x_1,x_2],\\
		u_+(x), \quad & x\in \mathbf{T} \backslash [x_1,x_2], 
		\end{cases}
\end{align*}
where $\rho(x)$ is defined in \eqref{eq:def-rho(x)} satsifying $\rho(x_1)=\rho(x_2)=0$  and $\rho(x)>0$ for any $x\in (x_1,x_2) $.
$w_0(x)$ is a viscosity subsolution of \eqref{0-3} since
\begin{align*}
	&\,\frac{1}{2}(\partial_x w_0(x))^2+V(x)+\lambda  w_0(x)\\
	=&\, \frac{1}{2}(u_+'(x)+  \rho'(x))^2+V(x)+\lambda  (u_+(x)+  \rho (x) )\\
	=&\, \frac{1}{2}(u_+'(x))^2+V(x)+\lambda u_+(x) + \frac{1}{2}(\rho'(x))^2+\lambda \rho(x)+u_+'(x)\cdot \rho'(x) \leqslant 0, 
\end{align*}
where the last inequality holds due to \eqref{eq:ma2-pf-subsolution}. Since $w_0(y)=u_+(y)$ for any $y\in \pi_x S$, we have 
$$
 \inf_{y\in \pi_x S} h_{y,u_+(y)}(x,t) = \inf_{y\in \pi_x S} h_{y,w_0(y)}(x,t)  \geqslant  \inf_{y\in \T} h_{y,w_0(y)}(x,t)  = T_t^- w_0(x) \geqslant  w_0(x).
 $$
 Lemma \ref{lem3} and $\pi_x S\cap (x_1,x_2)=\emptyset$ imply that $\pi_x\Phi_{-\tau }^H S\cap (x_1,x_2)=\emptyset$ for any $\tau\in \R$, then $w_0(y)=u_+(y)$ for any $y\in \pi_x \Phi_{-\tau }^H S$. Replacing $S$ by $\Phi_{-\tau }^H S$,  we have that
$$
\varphi_S(x)=\lim_{\tau\to +\infty} \inf_{y\in \pi_x \Phi_{-\tau }^H S} h_{y,u_+(y)}(x,\tau ) \geqslant w_0(x).
$$
This implies that
$$
	\Big \{x\in (x_1,x_2)\ |\ \varphi_S(x) = u_+(x) \Big \}=\pi_x S\cap (x_1,x_2)=\emptyset.
$$

\medskip
 
\noindent \textbf{Step 6:}
At last, we prove item (2) in  Lemma \ref{lem:pf-thm5-step4-main}, i.e., $v(x)=\min \{u_1(x),u_2(x)\}  >u_+(x)$ for any $x\in (x_1,x_2)$.
For any fixed $x\in (x_1,x_2)$,  there exists $T_0>0$ such that for any $t\geqslant T_0$, $x\notin \Phi_{-t}^H [x_0,x_2]$ and $x\notin \Phi_{t}^H [x_1,x_0]$. Then by \eqref{eq:pf-Phi-t-decreasing}, \eqref{eq:thm-5-(5.3)} and  \eqref{eq:thm1.4-pf-varphi_s=s}, we get that
\begin{align*}
	u_2(x)=&\,  \lim_{t\to +\infty}  \varphi_{\Phi_{t}^H [x_1,x_0]}(x)  \geqslant \varphi_{\Phi_{T_0}^H [x_1,x_0]}(x)\geqslant w_{\Phi_{T_0}^H [x_1,x_0]}(x,0) > u_+(x),\\
	u_1(x)=&\, \lim_{t\to -\infty}  \varphi_{\Phi_{t}^H [x_0,x_2]}(x)  \geqslant \varphi_{\Phi_{-T_0}^H [x_0,x_2]}(x)\geqslant  w_{\Phi_{-T_0}^H [x_0,x_2]} (x,0)> u_+(x).
\end{align*}
 This implies that for any $x\in (x_1,x_2)$, there holds $v(x)=\min \{u_1(x),u_2(x)\}  >u_+(x).$
 \end{proof}

\appendix
\section{Appendix: Comparison principles for stationary contact Hamilton-Jacobi equations}\label{appendix-A}
Recall that $M$ denotes a smooth connected closed manifold. Let $H(x,p,u):T^*M \times \mathbf{R} \to \mathbf{R}$ be a smooth function.
The following comparison theorem is well-known.
\begin{proposition}(Comparison principle I,\,\cite[Theorem 2.4]{Bar94})\label{prop:comparison theorem} 
	Assume $H(x,p,u)$ is strictly increasing in $u$ for each $(x,p) \in T^*M$. Suppose $f(x)$ and $g(x)$ are a Lipschitz continuous viscosity subsolution and supersolution,  respectively, of
	\begin{align}\label{7-1}
	H(x,\nabla u(x),u(x)) = 0, \quad x \in M. 
	\end{align}
	Then $f(x) \leqslant g(x)$ for all $x \in M$.
\end{proposition} 
In Sect. 3 we require a comparison principle for the setting in which $H(x,p,u)$ is strictly decreasing in $u$.
\begin{proposition}[Comparison principle II]\label{prop:comparison-decreasing}
	Assume $H(x,p,u)$ is strictly convex in $p$ and strictly decreasing in $u$. Let $f(x)$ and $g(x)$ be a Lipschitz continuous viscosity subsolution and a semi-convex almost everywhere supersolution, respectively, of equation \eqref{7-1}.
	Then $f(x) \geqslant g(x)$ for all $x\in M$.
\end{proposition} 
\begin{proof}
	Since $f$ is a viscosity subsolution of \eqref{7-1}, then it is an almost everywhere subsolution, i.e.,
	$$
	H(x,\nabla f(x),f(x))\leqslant 0 , \quad \text{for\, a.e.}\ x\in M.
	$$
	This implies that 
	$$
	H(x,-\nabla (-f)(x), -(-f)(x)) \leqslant 0, \quad \text{for\, a.e.} \ x\in M.
	$$
	Thus $-f$  is  an almost everywhere subsolution of $H(x, -\nabla u(x),-u(x))=0 $. Due to the convexity of $H(x,p,u)$ in $p$, one can deduce that $-f$  is  a viscosity subsolution of the above equation.

	Since $g$ is a semi-convex almost everywhere supersolution of \eqref{7-1}, then $D^+g(x)=\emptyset$ for any $x\in M \backslash\mathcal{D}(g)$ and 
	$$
	H(x,\nabla g(x),g(x))\geqslant 0 , \quad \forall x\in \mathcal{D}(g),
	$$
	where $\mathcal{D}(g) $ denotes the set of all points of differentiability of $g$. 
	Notice that $D^-(-g)(x)=-D^+g(x)= \emptyset$ for any $ x\in M \backslash  \mathcal{D}(g)$. This implies that for any $x\in M$,
	$$
	H(x,-p,-(-g)(x))\geqslant 0 , \quad \forall p\in D^-(-g)(x).
	$$
	Thus $-g$ is a  viscosity supersolution of $H(x, -\nabla u(x),-u(x))=0 $. Here, $D^+k(x)$ (resp. $D^-k(x)$) denotes the Fr\'echet superdifferential (resp. subdifferential) of the function $k$ at $x$. 
	
	Hence, by Proposition \ref{prop:comparison theorem}, we have 
	$$
	-f\leqslant -g,
	$$
	and thus  $f \geqslant g$.
\end{proof}

\bigskip

\noindent {\bf Data availability}\,\, No datasets were generated or analysed during the current study	
 
\medskip   
\noindent   {\bf Conflict of interest }\,\, We have no conflict of interest to disclose
  
\medskip
  	
  \section*{Acknowledgements}
  Kaizhi Wang is supported by
  National Natural Science Foundation of China (Grant No. 12525107). Jun Yan is supported by National Natural Science Foundation of China  (Grant Nos. 12231010, 12571197). Kai Zhao is  supported by National Natural Science Foundation of China (Grant No. 12301233).

\end{document}